\documentclass[a4paper,11pt]{article}

\usepackage[top=3.0cm,bottom=3.0cm,left=2.5cm,right=2.5cm]{geometry}
\usepackage[T1]{fontenc}
\usepackage[utf8]{inputenc}
\usepackage{lmodern}
\usepackage{microtype}
\usepackage[english]{babel}
\usepackage{amsmath,amssymb,amsthm,mathtools}
\usepackage{needspace}
\usepackage{enumitem}
\usepackage{cite}
\usepackage{tikz}
\definecolor{ink}{RGB}{22,53,77}
\definecolor{teal}{RGB}{0,97,99}
\usepackage[hidelinks,hypertexnames=false,bookmarksnumbered,pdfencoding=auto,psdextra]{hyperref}
\allowdisplaybreaks[2]
\setlist[enumerate]{leftmargin=2.2em,itemsep=0.15em,topsep=0.25em}
\setlist[itemize]{leftmargin=2.0em,itemsep=0.15em,topsep=0.25em}

\newtheorem{lemma}{Lemma}[section]
\renewcommand{\thelemma}{\ifnum\value{section}>0\relax\thesection.\fi\arabic{lemma}}
\newtheorem{theorem}[lemma]{Theorem}
\newtheorem{corollary}[lemma]{Corollary}
\newcommand{\PP}{\mathcal P}
\newcommand{\Oh}{O_5}
\newcommand{\sln}[2][\bigskip]{\par#1\noindent\textit{#2.}\enspace}
\newcommand{\papertitle}{A proof of the Borodin--Kostochka conjecture}
\newcommand{\paperauthor}{Hongyang Wang}
\newcommand{\paperkeywords}{Borodin--Kostochka conjecture, graph coloring, maximum degree, clique number, critical graph}
\hypersetup{
  pdfauthor={\paperauthor},
  pdftitle={\papertitle},
  pdfsubject={Vertex coloring of graphs of maximum degree at least nine},
  pdfkeywords={\paperkeywords}
}

\title{\papertitle}
\author{\paperauthor\thanks{Email address: \href{mailto:hwanghj@connect.ust.hk}{hwanghj@connect.ust.hk}}\\[0.35em]
  \normalsize Department of Mathematics, Hong Kong University of Science and Technology\\
  \normalsize Clear Water Bay, Hong Kong}
\date{}

\begin{document}
\maketitle

\begin{abstract}
In 1977 Borodin and Kostochka conjectured that every finite simple graph of maximum degree $\Delta\ge9$ with no clique of order $\Delta$ is $(\Delta-1)$-colorable. We prove this conjecture.
\end{abstract}



\section{Introduction}

We consider finite simple graphs and proper vertex colorings. Write $\chi$, $\Delta$ and $\omega$ for the chromatic number, maximum degree and clique number of a graph $G$, respectively. By Brooks' theorem~\cite{Brooks}, if $\chi>\Delta\ge3$, then $G$ contains a clique of order $\Delta+1$. How large a clique must $G$ contain when $\chi=\Delta$? In 1977 Borodin and Kostochka~\cite{BK} proved that $\omega\ge\lceil\Delta/2\rceil$ in this case for $\Delta\ge7$. They note in Remark~3 that Catlin obtained the same bound independently. For $\Delta\ge9$, Borodin and Kostochka conjectured that $\chi=\Delta$ forces $\omega=\Delta$.

Cranston and Rabern~\cite{CRB} proved that $\omega\ge\Delta-3$ whenever $\chi=\Delta\ge13$. Reed~\cite{R} proved the conjecture for $\Delta\ge10^{14}$. In a preprint, Liu, Sun, Wang and Zeng~\cite{LSWZ} obtained the bound for connected graphs with $\Delta\ge5.3\times10^6$. Other preprints report thresholds of $750$ (Chen~\cite{Chen}), $550$ (Wu and Peng~\cite{WP}) and $279$ (Correia~\cite{Correia}). We prove the conjecture in the following form.

\begin{theorem}\label{thm:main}
Every graph $G$ with $\Delta(G)\ge9$ satisfies $\chi(G)\le\max\{\omega(G),\Delta(G)-1\}$.
\end{theorem}

For $\chi=\Delta\ge9$ this gives $\Delta\le\omega\le\chi$. The threshold nine is sharp. In Catlin's example~\cite{C79}, replace each vertex of a five-cycle by a triangle and add all edges between successive triangles. Then $\Delta=8$ and $\omega=6$. Every stable set has size at most two, so $\chi\ge\lceil15/2\rceil=8$. For an 8-coloring, index the triangles cyclically by $\mathbb Z_5$. Use colors $i,i+2$ in triangle $i$ and three new colors on the remaining five-cycle.

The reduction to maximum degree nine follows from Theorem~6.5 of Catlin~\cite{C76}. In Lemma~1.9, Cranston and Rabern~\cite{CR} also credit Kostochka with this reduction. Thus for $\Delta=9$ and $\omega\le8$ we seek an 8-coloring, or equivalently a partition into two 4-colorable parts. Rowshan and Taherkhani~\cite{RT} showed that one can partition $V(G)$ into two $K_5$-free parts, but either part may still require five colors. We make the two parts 4-colorable in turn by choosing moves on one side that preserve the graph induced by the other up to isomorphism.

\Needspace{2\baselineskip}
\sln{Forbidden induced subgraphs}%
A graph is $H$-free if it contains no induced copy of $H$. The conjecture holds for claw-free graphs, in particular for line graphs of multigraphs (see~\cite{CRclaw,R11}). Catlin's example is itself the line graph of a five-cycle with each edge tripled. The conjecture also holds for connected hammer-free graphs and for $(K_3\cup K_1)$-free graphs (see~\cite{CLL,LL}). For every integer $t\ge3$, Yuan~\cite{Y} proved that a $(K_t\cup K_1)$-free graph with $\Delta\ge2t+1$ and $\omega<\Delta$ satisfies $\chi\le\Delta-1$.

Write $P_k$ and $C_k$ for the path and cycle on $k$ vertices, respectively. For results with additional exclusions in $P_5$-free, $(P_2\cup P_3)$-free and $(P_7,C_4)$-free graphs, see~\cite{CLR,GP21}, \cite{CLZ,LLZ,LLW} and~\cite{CWZ}, respectively. Gupta, Pradhan and Swain~\cite{GPS} treated $(P_6,C_4)$-free graphs in a preprint. In a separate preprint~\cite{WangP6}, the author proved the conjecture for all $P_6$-free graphs. A \emph{diamond} is $K_4$ minus an edge. For partial results on diamond-free graphs, see~\cite{FC,FD,GHJM,WY}. Theorem~\ref{thm:main} settles Fiujlaali's Problem~11~\cite{FC} for this class.

An odd hole is an induced odd cycle of length at least five. Chen, Lan, Lin and Zhou~\cite{CLLZ} proved $\chi\le\max\{4,\omega,\Delta-1\}$ for graphs with no odd hole. Galindo, McDonald and Shan~\cite{GMS} showed that if $G$ is connected with $\chi=\Delta\ge9$ and $\omega<\Delta$, then some odd hole consists entirely of vertices of degree at least $\Delta-1$.

\Needspace{4\baselineskip}
\sln{Maximum degree nine}%
A counterexample with $\Delta=9$ would have $\chi=9$ and $\omega\le8$ by Brooks' theorem. The bound of Borodin and Kostochka gives $\omega\ge\lceil9/2\rceil=5$, and a theorem of Cranston and Rabern~\cite{CRB} gives a four-clique of vertices of degree nine. Cranston and Rabern~\cite{CR} also showed that the conjecture is equivalent to requiring a triangle with at least six common neighbors whenever $\chi=\Delta=9$. Galindo and McDonald~\cite{GM} found such a triangle in vertex-critical graphs with $\chi=\Delta=9$ avoiding three specified configurations involving degrees and induced odd cycles. Here vertex-critical means that deleting any vertex lowers the chromatic number. In a diamond-free graph such a triangle gives a nine-clique, since the common neighbors of an edge form a clique. Lemma~\ref{lem:trianglebound} excludes such triangles in a minimum counterexample.

Call a graph \emph{$k$-critical} if it has chromatic number $k$ and every proper subgraph is $(k-1)$-colorable. Haxell and Naserasr~\cite{HN} showed that the conjecture follows if every 8-critical graph of maximum degree at most eight is regular and admits a coloring from every nonconstant assignment of seven-element lists from a common palette of eight colors.

\Needspace{4\baselineskip}
\sln{Partitions}%
Take a 9-critical subgraph $H$ of a counterexample with $\Delta=9$. Each $H-v$ is 8-colorable. Over all $v$ and partitions of $H-v$ into two 4-colorable parts, minimize the number of edges within the parts. Each part contains at least four neighbors of $v$, or the coloring extends. Some part contains exactly four since $d_H(v)\le9$. By Mozhan's lemma, these four form a clique. Exchanging $v$ with any of them preserves the minimum (see Lemmas~2.1(c) and~2.2 of Kostochka, Rabern and Stiebitz~\cite{KRS}).

We keep both parts $K_5$-free but allow several vacancies. Once we fill them, it suffices to exclude 5-critical subgraphs, the minimal obstructions to 4-colorability. One obstruction is the nine-vertex graph $\Oh$. Take a triangle, a disjoint four-clique and two nonadjacent vertices $x,y$. Join each to the triangle and to a different half of the four-clique. A 4-coloring would give $x,y$ the same color, leaving only three for the four-clique. Kostochka, Rabern and Stiebitz~\cite{KRS} showed that $\Oh$ is the only 5-critical graph of maximum degree five whose degree-five vertices are independent.

We charge five per vacancy and assign a cost to each side using packings of four-cliques. If inserting a vertex creates a five-clique $F$, consider the five ways to delete a vertex of $F$. Packing the other four vertices together with the same packing outside $F$ gives a common upper bound on the five decreases in that side's cost (Lemma~\ref{lem:alternatives}). At minimum total cost we can pass each vacancy along until we can fill it (Corollary~\ref{cor:full}).

At this minimum every 5-critical subgraph $J$ of either side has maximum degree at most five (Lemma~\ref{lem:primary}). By keeping the ends of a suitable matching on opposite sides, we can arrange that the degree-five vertices in each $J$ induce a disjoint union of cliques. In each clique the vertices have the same four neighbors on the other side, themselves a clique (Theorem~\ref{thm:separate}).

\Needspace{4\baselineskip}
\sln{Exchanges}%
An exchange may destroy one 5-critical subgraph and create another. The mere availability of an exchange can exclude vertices from every such subgraph. Suppose a trial $x\to y$ as in Section~\ref{sec:moves} would replace $x$ on side $X$ by $y$ from the other side. No 5-critical subgraph of $G[X]$ can contain a vertex of $X-\{x\}$ adjacent to $y$ but not to $x$ (Lemma~\ref{lem:trial}).

At an optimal partition, consider the vertices of $X$ that can be vacated at no cost. Group them by their four neighbors on the other side. A move interchanges a group member and one of these neighbors, preserving the union of the two sets.

Suppose $J$ is a 5-critical subgraph of $G[X]$ built from $K_5$ by Ore compositions. We can choose a move $x\to y$ after which no later move on $X$ can use the same group (Theorem~\ref{thm:noore}). We apply Lemma~\ref{lem:trial} to the reverse trial $y\to x$ without making it. The set of groups usable in some finite continuation can only shrink, since we can prefix any continuation by the moves already made. Minimizing its size therefore excludes all such $J$ from then on.

For each remaining 5-critical subgraph, the reduction in Section~\ref{sec:critical} gives a non-Ore 5-critical graph $J_0$. Let $\ell$ and $h$ count its vertices of degrees four and five, respectively. The density bound of Kostochka and Yancey~\cite{KY} gives $\ell\le h+2$. For certain vertices of degree five in $J_0$ we seek two suitable neighbors of degree four apiece. Choices for different vertices must be in different components of a fixed subgraph of $G[X]$. If two such vertices $x,u$ have suitable neighbors in the same component, we can move $x$ so that the component meets no 5-critical subgraph on $X$ while $x$ is away. This prevents $u$ from leaving. We charge the departure of $x$ to $u$. A count of the edges leaving the original subgraph lets us eliminate all such conflicts (Lemma~\ref{lem:noconflict}). If a 5-critical subgraph remained, we could now make the choices ruled out by Lemma~\ref{lem:count}. Thus $G[X]$ is 4-colorable. We repeat the argument on the other side and use disjoint palettes.

\Needspace{4\baselineskip}
\sln[\smallskip]{Other proofs}%
The first version of this paper was posted on \href{https://doi.org/10.5281/zenodo.25456630}{Zenodo (doi:10.5281/zenodo.25456630)} and submitted to \href{https://arxiv.org/abs/2612.33470v1}{arXiv (2612.33470v1)} on 20~December 2026. On 22~December, Rabern and Vlessis~\cite{bkdb} completed a Lean~4 proof of the conjecture using a related partition potential. Their subsequent proof~\cite{RV} combines their cut argument with ideas from Sections~\ref{subsec:reduction}, \ref{sec:critical} and~\ref{sec:moves} of this paper.

\section{Cliques in a minimum counterexample}

\subsection{Reduction to maximum degree nine}\label{subsec:reduction}

We prove that for every integer $k\ge9$,
\begin{equation}\label{eq:uniform}
       \Delta(G)\le k,\quad \omega(G)\le k-1
       \quad\Longrightarrow\quad \chi(G)\le k-1 .
\end{equation}
Taking $k=\max\{\Delta(G),\omega(G)+1\}$ gives Theorem~\ref{thm:main}.

If $G$ violates \eqref{eq:uniform} at $k\ge10$, deleting a maximal stable set meeting every $q$-clique, where $q=k-1$, gives a violation at $k-1$. Indeed, each remaining vertex loses a neighbor and the set costs only one color. Any maximal stable set works if $\omega<q$. For $\omega=q$ such a set exists by King's theorem~\cite{King} since $q>2(\Delta+1)/3$. Here is a direct count.

Group the $q$-cliques by the components of their intersection graph. In each group $i$ their union $U_i$ and intersection $S_i$ satisfy
\[
 |U_i|=q+r_i,\qquad 0\le r_i\le2,\qquad |S_i|\ge q-r_i .
\]
Indeed, add the cliques one at a time, each after the first meeting an earlier one. Given current union $U$ and intersection $S$ satisfying the bounds, the next clique $Q$ misses at most two vertices of the earlier clique it meets, since both are contained in a closed neighborhood of size at most $q+2$. Hence $|S\cap Q|\ge q-4>0$, giving $|U\cup Q|\le q+2$. Since $(S-Q)\cup(Q\cap U)$ is a clique, $|S-Q|\le|Q-U|$, preserving $|U|+|S|\ge2q$.

Let $T(J)$ count stable choices of one vertex from each $S_i$ for $i\in J$, with $T(\varnothing)=1$. For $i\in J$, let $I=J-\{i\}$. We show $T(J)\ge4T(I)$ by induction on $|J|$. Each edge from $S_i$ to some $S_j$, $j\in I$, forbids at most $T(I-\{j\})\le T(I)/4$ extensions. The unions are disjoint and each vertex of $S_i$ has at most $2-r_i$ neighbors off $U_i$, so $T(J)\ge |S_i|(1-(2-r_i)/4)T(I)\ge4T(I)$ since $q\ge9$. Extend a choice for all groups to a maximal stable set.

\subsection{Minimality and color lists}

If \eqref{eq:uniform} fails, take a \emph{host} $G$ of minimum order with $\Delta\le9$, $\omega\le8$ and no 8-coloring. Every smaller graph with these bounds is 8-colorable, even if constructed using new vertices or edges. Coloring $G-v$ gives $\chi(G)=9$ and $d(v)\ge8$ for each $v$.

Write $X+x$ and $X-x$ for adjoining and deleting a vertex, $N_X(v)=N(v)\cap X$ and $d_X(v)=|N_X(v)|$. A vertex \emph{sees} its neighbors and \emph{misses} its nonneighbors. Disjoint sets are \emph{anticomplete} if no edge joins them. After 8-coloring the exterior $G-W$ of $W$, the colors absent from the colored neighbors of $i\in W$ form its \emph{list}, of size at least $d_W(i)-1$.

By Hall's theorem, an indexed family of lists has distinct representatives if and only if each subfamily of $r$ lists has at least $r$ colors in its union. On an $m$-clique with lists of size at least $m-1$, only the full family can violate this condition, and then all lists are the same set of $m-1$ colors.

\begin{lemma}\label{lem:outside}
If a vertex $h$ outside an $m$-clique $F$ sees at least three members and misses at least two, it sees exactly three. In any 8-coloring of $G-h$, let $S$ be the colors on $F$, and $M_i$ the lists against the exterior of $F+h$. Then
\[
 |M_h|=2,\quad M_i\subseteq S\quad(i\in F),\qquad
 M_v=S-M_h\quad(v\in F-N(h)).
\]
In particular $h$ and each such $v$ have respectively six and $10-m$ neighbors outside $F+h$, all differently colored within each neighborhood.
\end{lemma}

\begin{proof}
Let $U=N_F(h)$ and $V=F-U$. Every color in $M_h$ occurs on $U$, or we can color $h$. For each $\eta\in M_h$, assigning $\eta$ to $h$ spoils Hall's condition on $F$. Thus some $X_\eta\subseteq F$ has original list union of size $|X_\eta|$, with $\eta$ occurring in these lists only on $U$. Indeed, deleting $\eta$ on $U$ must shrink this union by one. The union is precisely the set of colors on $X_\eta$. Each $X_\eta$ meets $U$, where $|M_u|\ge m-1$, so $|X_\eta|\ge m-1$. Any two of size $m-1$ share a member of $U$ since $|U|\ge3$. Its list equals both unions, so the original coloring gives the same set of vertices. Thus a smallest $X_\eta$, say $X$, is contained in all the others.

Since $|V|\ge2$, $X\cap V\ne\varnothing$. For each $v\in X\cap V$, $|M_v|\ge m-2$ and $M_v\subseteq S-M_h$. Thus $|M_h|\ge|U|-1\ge2$ forces $M_v=S-M_h$, $|M_h|=2$ and $|U|=3$. If $X=F-x$, the old color of $x$ is absent from $M_v=S-M_h$, so it belongs to $M_h$. Thus $x\in U$ and $M_x\subseteq S$, or recoloring $x$ outside $S$ frees its color for $h$. The exterior color counts attain the degree bounds.
\end{proof}

\begin{lemma}[A repeated color]\label{lem:repetition}
Let $C$ consist of $c\ge2$ universal vertices in $G[U]$, with $s=|U|$ and $B=U-C$. After 8-coloring the exterior, any partial list coloring of $B$ extends over $B$. If a color repeats on $B$, it occurs just twice and no other color repeats. Then all lists on $C$ coincide in a set of size $s-2$ containing every color used on $B$. Each member of $C$ has $10-s$ exterior neighbors, carrying the same $10-s$ distinct colors at every member.
\end{lemma}
\begin{proof}
Finish $B$ greedily since each $v\in B$ has at least $d_B(v)+c-1$ choices. With a repetition we use at most $|B|-1$ colors, leaving at least $(s-2)-(|B|-1)=c-1$ on each list of $C$. Failure of Hall's condition forces identical residual sets of size $c-1$ and equality throughout.
\end{proof}

\begin{lemma}[Small additions]\label{lem:small}
No set of nine vertices induces a graph whose complement has maximum degree at most two and at most six nonisolated vertices. Consequently, one may add edges to a proper induced subgraph of the host and still 8-color it if the resulting maximum degree is at most nine and the graph of added edges has maximum degree at most two on at most six endpoints.
\end{lemma}
\begin{proof}
Suppose such a set exists. Its complement $M$ has an edge and at least three isolates, which we take as $C$ in Lemma~\ref{lem:repetition}. Color the exterior. Each list has size at least five, so the ends of each edge of $M$ share at least two choices. Two disjoint edges would allow two distinct repeated colors. Thus apart from isolates $M$ is a path of length one or two or a triangle. A two-edge path violates Lemma~\ref{lem:outside} at its center. For a triangle, prescribe any listed color at one vertex and give the others a common color. By Lemma~\ref{lem:repetition}, all three lists are contained in the common set of seven colors on $C$. They therefore share a color, giving a forbidden triple repetition.

For a single edge $pq$, giving its ends a common color shows that each vertex of the remaining seven-clique $C$ has one exterior neighbor. Their set $Z$ is monochromatic in every exterior coloring. If $Z=\{z\}$, then $p,q,z$ are independent since $\omega\le8$. Color off $C,p,q,z$ and give the three a common color, possible since together they see at most six exterior vertices. Now finish $C$.

Otherwise adding an edge between any two members of $Z$ in the exterior forces a nine-clique by minimality, since each lost a neighbor in $C$. Thus each pair sees a common exterior seven-clique, so each member sees at most two of $C$ and $|Z|\ge4$. Fix $z,z'\in Z$ and their seven-clique $Y$. For each other $t\in Z$ the seven-clique for $z,t$ overlaps $Y$ in at least six by the degree of $z$. But $Y$ has room for only seven edges to all such $t$.

The consequence follows by minimality, since any new nine-clique would have all its missing edges among the additions.
\end{proof}

For 9-mules, the restrictions in Lemmas~\ref{lem:eight} and~\ref{lem:trianglebound} follow from Corollary~2.11 and Lemma~2.16 of Cranston and Rabern~\cite{CR}, respectively. We derive both from the minimum order of $G$.

\begin{lemma}\label{lem:eight}
Every vertex outside an eight-clique has at most one neighbor in it.
\end{lemma}
\begin{proof}
Fix an eight-clique $F$ and choose $z$ outside it maximizing $|U|$ for $U=N_F(z)$. Suppose $|U|\ge2$. Let $V=F-U$ and $H=G-F$. By Lemmas~\ref{lem:outside} and~\ref{lem:small}, $|U|\le3$.

For $b\in V$, join $z$ in $H$ to $N_H(b)$. At most two edges are needed, paid for by losses to $U$ at $z$ and to $b$ at each target. Color by Lemma~\ref{lem:small} and give $b$ the color of $z$. Apply Lemma~\ref{lem:repetition} to $F+z$ with universal set $U$. Each $u\in U$ has a further neighbor $x_u$ in $H$, all of the same color different from that of $z$.

Two distinct $x_u$ could be separated by adding their edge in the same trial, paid for by losses to $U$ independently of $b$. Thus all coincide at $x$, missing $V$ by maximality. For $b'\in V-b$ also join $x$ to $N_H(b')$. The two stars satisfy Lemma~\ref{lem:small} since neither center is a leaf and any common leaf lost both $b,b'$. As above $z,x$ get distinct colors. Give these to $b,b'$ respectively. The repeated color at $z,b$ forces every color used off $U$ in $F+z$ to belong to the lists on $U$, yet the color at $b'$ is forbidden by $x$.
\end{proof}

\subsection{Proxies and the triangle bound}\label{subsec:proxy}

To give nonadjacent vertices $p,q$ a common color, delete a set containing them and add a \emph{proxy} for these \emph{owners}, adjacent to their surviving neighbors. Its color is available at both against the surviving vertices. We may use two proxies on disjoint pairs and optionally join them. Each surviving vertex loses a separate edge for each proxy it sees.

With no other changes, the graph is 8-colorable if the maximum degree stays at most nine. Indeed, a nine-clique with one proxy requires its owners to cover an old eight-clique, contrary to Lemma~\ref{lem:eight}. With both proxies each pair must cover the same old seven-clique. One owner per pair sees at least four of it, hence at least six by Lemma~\ref{lem:outside}. These two owners and the seven-clique violate Lemma~\ref{lem:small}.

With one proxy whose owners each see at most five surviving vertices, we may also add a star of at most two edges among the survivors under the same degree bound. A nine-clique must use the proxy by Lemma~\ref{lem:small}. Omitting the center if necessary leaves an old seven-clique covered by the owners, yet each sees at most three by Lemma~\ref{lem:outside}.

\begin{lemma}\label{lem:trianglebound}
Every triangle in $G$ has at most five common neighbors.
\end{lemma}
\begin{proof}
Let $P$ be the common neighbors of a triangle $T$ and suppose $n=|P|\ge6$. Then $n\le7$ and $P$ has no five-clique by Lemma~\ref{lem:eight}. Write $R=G-(T\cup P)$ and $d(p)=d_P(p)$. For $n=6$ each member of $T$ sees at most one vertex of $R$. If all three do, ensure the edge between two distinct such neighbors, possible by Lemma~\ref{lem:small} since each lost a neighbor in $T$ and none sees all of $T$. Color $R$ respecting this possible edge. By Lemma~\ref{lem:repetition} with universal set $T$, every partial list coloring of $P$ extends over $P$ and at least six colors are needed. Indeed, for $n=6$ any repetition would require one exterior neighbor of the same color at each member of $T$.

Minimize the number of colors on $P$. Each singleton $p$, alone in its color, can change color since $d_R(p)\le6-d(p)$ leaves at least $d(p)+2$ choices. It can change only to an unused color, and singletons allowing the same one form a clique, or two could change together. Thus the singletons partition into at most two cliques. Seven colors would force a clique, so exactly six are used.

Take a nonedge $xy$ of $P$ maximizing $d(x)+d(y)$. A nonedge between the two cliques of the $12-n$ singletons gives $d(x)+d(y)\ge10-n$. A proxy for $x,y$ in $R$ sees at most $12-d(x)-d(y)\le9$ vertices. At $n=6$ both singleton cliques have size at least two, so each owner sees at most five in $R$ and we may keep the possible edge, paid for separately by losses to $T$. Recolor $R$ with the proxy and give $x,y$ its color. This rules out $n=6$.

At $n=7$ finish $P$. The five singletons now split into cliques $A,B$ since six colors are again optimal. Some cross pair is nonadjacent. If every cross nonedge has degree sum at most three, its ends see only their own cliques since $|A|+|B|=5$. Every singleton then misses one of these ends, hence sees neither $x$ nor $y$, contrary to $d(x)+d(y)\ge3$. Hence some cross nonedge has degree sum at least four, as does $xy$ by maximality. Their proxies see at most eight vertices each in $R$, so we can join them and obtain two distinct repeated colors, a contradiction.
\end{proof}

In particular, adding arbitrary edges on at most six endpoints to a proper induced subgraph of $G$ still gives an 8-colorable graph if the maximum degree stays at most nine. A new nine-clique would have at least three untouched vertices, violating Lemma~\ref{lem:trianglebound}.

\subsection{Overlapping cliques}

Call the differences of two cliques sharing $j\ge2$ vertices their \emph{wings}. Given two disjoint nonedges across the wings, the ends of at least one pair together see at least nine vertices outside the union. Otherwise delete the union, use two adjacent proxies and copy their colors to the pairs. This gives two distinct repeated colors on the wings, impossible by Lemma~\ref{lem:repetition} since the $j$ shared vertices are universal in the union.

\begin{lemma}\label{lem:two}
Intersecting six-cliques meet in at least four vertices, and if they meet in four, their union lacks at most one edge. A seven-clique and a five-clique that meet have at least four vertices in common.
\end{lemma}
\begin{proof}
In both cases the union is in a closed neighborhood, so $j\ge2$. Each cross pair sees at most eight exterior vertices by the clique sizes. Hence some vertex meets every missing edge between the wings. Deleting it gives a clique of order at least $11-j$, impossible for $j=2$ and, by Lemma~\ref{lem:eight}, for $j=3$. At $j=4$ in the first case, two missing edges would leave their common endpoint seeing exactly five of a seven-clique, contrary to Lemma~\ref{lem:outside}.
\end{proof}

\begin{lemma}\label{lem:tips}
Let $U$ induce a clique $C$ (the core) of size $c\ge4$ joined to $t\ge2$ independent vertices called tips, with $s=c+t\le8$. In every 8-coloring of the exterior of $U$ all lists on $C$ are identical of size $s-2$. In particular each core vertex has exactly $10-s$ exterior neighbors carrying distinct colors, and the same colors occur at every such neighborhood. The pair $(c,t)=(4,4)$ is impossible.
\end{lemma}
\begin{proof}
Each tip has at least $c-1$ choices. If two tips share a choice, use it and apply Lemma~\ref{lem:repetition}. This covers $t\ge3$ since $t(c-1)>8$.

For two tips with disjoint lists apply Hall's theorem to all $c+2$ vertices. Any test containing both tips has at least $2(c-1)\ge c+2$ colors, and any test meeting the core has at least $c$. Only the core with one tip can fail, forcing all core lists to coincide in a set of size $c$, as claimed.

If $c=t=4$, prescribe any tip color. Two of the other three lists intersect since $3\cdot3>8$. Thus every tip list is contained in the common set of six colors on the core. Give a pair a common color. The other two lists intersect or together cover these six colors, so in the latter case one contains that color. Either way two colors suffice for the four tips, a contradiction.
\end{proof}

\begin{lemma}\label{lem:tipsexterior}
Let $U$ be as in Lemma~\ref{lem:tips}, with every vertex outside the core complete to it included among the tips. A vertex outside $U$ seeing a core vertex has at most $9-s$ neighbors in $U$. A five-clique not contained in $U$ cannot meet both the core and a second vertex of $U$. If $s\ge7$, no such five-clique meets the core.
\end{lemma}
\begin{proof}
Let $H=G-U$, $E=\{v\in H:d_H(v)\le7\}$ and $k=10-s$. A vertex $u\in H$ seeing a core vertex misses another $b$, by the choice of $U$. In fact $|N(u)\cap(U\cup E)|<k$. Otherwise let $P=N_H(b)$, delete $U$ and $D=(N(u)\cap E)-P$, and join $u$ to all of $P$. Since $|P|=k$ by Lemma~\ref{lem:tips}, $u$ lost at least $k-|N(u)\cap P|$ neighbors, and each target lost $b$. Only $1+k\le5$ endpoints are involved. Color the smaller graph and restore $D$ greedily since $d_H\le7$ there. The color of $u$ is absent from $P$, contradicting that lemma.

A five-clique meeting $U$ at least twice but not contained in it has all its exterior vertices in $E$. If it meets the core, each such vertex has at least four neighbors in $U\cup E$, impossible. For $s\ge7$ a core member has at most three exterior neighbors.
\end{proof}

\subsection{Classes and special pairs}

Group five-cliques into connected components under adjacency by sharing four vertices. A \emph{class} is the union of the five-cliques in a component. Every clique of order at least five determines a class, since its five-subsets are connected under this adjacency.

\begin{lemma}\label{lem:class}
Each class induces one of the cliques of orders five through eight or a graph as in Lemma~\ref{lem:tips} with $c+t\le8$. In either case every five-clique in this union belongs to the component. Distinct classes containing six-cliques are disjoint.
\end{lemma}
\begin{proof}
Fix a component and take a largest clique $Q$ whose five-subsets belong to it. If the class is larger, a first five-clique leaving $Q$ gives a vertex $z$ seeing at least four of $Q$. By Lemma~\ref{lem:outside} and maximality, $z$ misses just one member $a$ of $Q$. Let $C=Q-a$ and take as tips all vertices complete to $C$, including $a,z$. Each belongs to the class by any four vertices of $C$. The tips are independent by maximality, and their union $U$ with $C$ has size at most eight by Lemma~\ref{lem:trianglebound} on a triangle of $C$. A first five-clique leaving $U$ would meet the core in at least three vertices, contrary to Lemma~\ref{lem:tipsexterior}.

In either shape the five-cliques are connected by single replacements. In a class containing a six-clique every vertex belongs to one, so two such classes meeting would be linked by Lemma~\ref{lem:two}.
\end{proof}

\begin{corollary}\label{cor:seven}
Every five-clique meeting a seven-clique belongs to its class. If two five-cliques meet in just one vertex, their union is disjoint from every seven-clique and at least one of them is maximal.
\end{corollary}
\begin{proof}
The first claim follows from Lemma~\ref{lem:two}. Two five-cliques meeting in one vertex cannot both extend to six-cliques by Lemma~\ref{lem:class}, since their union has size nine. A seven-clique meeting one belongs to its class. The shared vertex then sees at least six of the seven-clique, forcing the other five-clique to meet it too. This puts nine vertices in one class.
\end{proof}

\begin{lemma}\label{lem:twins}
Let a six-clique $D$ and a five-clique $F$ meet in at least two vertices. If their classes differ, then $D,F$ are themselves classes, their wings are anticomplete and $|D\cap F|\in\{2,3\}$. At intersection size two the classes necessarily differ and the common vertices are true twins of degree nine, that is, they have identical closed neighborhoods of size ten. Call $(D,F)$ in distinct classes with $|D\cap F|=3$ a \emph{special pair}.
\end{lemma}
\begin{proof}
At intersection size two the union has order nine, so the classes differ. Assume they differ. Sharing four vertices would link them. Both classes are complete, since otherwise a common edge would have a core end, contrary to Lemma~\ref{lem:tipsexterior} applied to the other clique or a five-subset of it. Corollary~\ref{cor:seven} bounds the order of the class of $D$ by six and Lemma~\ref{lem:class} that of $F$ by five.

At intersection size three a cross edge with the common triangle gives a five-clique linking the classes. At size two neither clique extends, so a cross edge gives disjoint cross nonedges, one at each end. Each pair sees at most $4+5-1$ vertices outside the union by the cross edge, impossible by the argument preceding Lemma~\ref{lem:two}.

Write $D\cap F=\{x,y\}$ in this last case. If $x,y$ have no common exterior neighbor, ensure the edge between their exterior neighbors if both exist. Put a proxy on any cross pair. The owners see at most four and five surviving vertices and the changes are paid for separately by losses to the pair and to $x,y$. Color and repeat the proxy color on the wings. Since $x,y$ are universal in the nine-set, each must have one exterior neighbor and these neighbors must have the same color, a contradiction.
\end{proof}

Fix a special pair. Write
\[
 D=L\cup W,\qquad F=L\cup S,\qquad
 |L|=|W|=3,\quad |S|=2,\quad H=G-(D\cup F).
\]
The sets $L,W,S$ are disjoint. Call $L=D\cap F$ the \emph{special triple}. Write $E_i=N_H(i)$ for $i\in D\cup F$.

\begin{lemma}\label{lem:specialcontacts}
Each exterior neighbor of a member of $L$ sees just that vertex in $D\cup F$. The only classes containing any member of $L$ are $D$ and $F$. Thus the special triples in a fixed $D$ are disjoint, and $F$ occurs with at most one partner.
\end{lemma}
\begin{proof}
Suppose $y\in H$ sees a member of $L$ and another vertex of $D\cup F$. It misses some $j\in L$ by Lemma~\ref{lem:trianglebound}. Join $y$ to all of $E_j$ and put a proxy on $w\in W,s\in S$. At $d_H(y)\le6$ there is room for two new edges and the proxy. At $d_H(y)=7$ only two neighbors are outside $H$, at least one in $L$, so choose $w,s$ missing $y$. The owners see at most four and five surviving vertices. Other vertices pay separately by losses to $j$ and the owners.

Color and give $w,s$ the proxy color. Lemma~\ref{lem:repetition} forces identical exterior colors at the universal vertices of $L$. Yet the color of $y$ is absent from $E_j$. Hence each member of $L$ has at most two exterior neighbors, each seeing only it in $D\cup F$. No five-clique through it can use either, giving the class assertions.
\end{proof}

\section{The potential and vacancy exchanges}

We assign vertices to two $K_5$-free sides, calling unassigned vertices \emph{vacancies}. Counting edges within sides and charging five per vacancy would let us vacate a vertex with five neighbors on its side at no cost. To compare the deletions when it completes a five-clique on the other side, we give each remaining four-clique the same weight.

\subsection{Packing four-cliques}

Identify vertex sets with their induced graphs when clear. Write $e(Y)$ for the number of edges of $Y$ and $e(S,T)$ for the number between disjoint sets $S,T$. A \emph{pack} is a four-clique. A \emph{packing} $\PP$ in $Y$ is a possibly empty family of disjoint packs. It covers $V(\PP)$ and leaves the other vertices \emph{unpacked}. Define
\[
 \alpha(Y)=\max_{\PP}\bigl(e(Y-V(\PP))+7|\PP|\bigr),
 \qquad m_Y(v)=\alpha(Y)-\alpha(Y-v).
\]
Call $m_Y(v)$ the \emph{marginal} at $v$. A \emph{tree of four-cliques} has a partition into four-cliques, called blocks, whose contraction gives a tree, retaining multiplicities. A single block qualifies. Since edges between blocks are bridges, every clique of order at least three is contained in a block. Let $t(Y)$ count the components of $Y$ of this kind.

\begin{lemma}\label{lem:pack}
We have $\alpha(Y)=e(Y)+t(Y)$. There is a greatest maximizing packing under inclusion. Its packs, called red, each meet no other four-clique in $Y$. The other vertices are \emph{ordinary}, inducing the \emph{ordinary graph} $W$, in which we measure ordinary degree. Every nonempty packing $\mathcal D$ in $W$ satisfies
\begin{equation}\label{eq:cut}
 e_{\mathrm{between}}(\mathcal D)+e\big(V(\mathcal D),W-V(\mathcal D)\big)>|\mathcal D|,
\end{equation}
where the first term counts edges between distinct packs once each. In particular every induced tree of four-cliques in $W$ has at least two edges to the rest of $W$.

Deleting $Z\subseteq W$ preserves the red packs and adds precisely those red in $W-Z$. In particular
\begin{equation}\label{eq:marginal}
 m_Y(x)=d_W(x)-t(W-x)\quad(x\in W).
\end{equation}
For $x$ in a red pack $m_Y(x)\le4$, so always $m_Y(x)\le\max\{4,d_Y(x)\}$.
\end{lemma}
\begin{proof}
Relative to $e(Y)$ we gain $7-6=1$ per pack and lose edges between packs and from packs to unpacked vertices, counted once each. A component of $Y[V(\PP)]$ on $k$ packs costs at least $k-1$ edges, with equality precisely when it is a component of $Y$ counted by $t(Y)$. Packing just these gives the formula.

Call a packing \emph{feasible} if dropping any $k$ packs cannot increase its value. Equivalently, at most $k$ edges run between the tested packs or from them to unpacked vertices, omitting edges to untested packs. No other four-clique can meet $1,2,3,4$ packs of a feasible packing, since its own edges in these tests number at least $3,3,5,6$ respectively.

Take an inclusion-maximal maximizing packing $\mathcal R$. It contains every feasible packing $\mathcal D$. Indeed $\mathcal R$ is feasible too, so we may insert the packs of $\mathcal D-\mathcal R$ together. Their cost is at most their number by testing them in $\mathcal D$, since every vertex still unpacked was unpacked there. Maximality therefore forces $\mathcal D\subseteq\mathcal R$.

Thus $\mathcal R$ contains every maximizer, so the empty packing uniquely maximizes on $W$. This gives \eqref{eq:cut} and $t(W)=0$. A tree of $k$ blocks has only $k-1$ edges between them. Deleting $Z\subseteq W$ keeps $\mathcal R$ feasible, so the new greatest maximizer contains it and adds just the greatest maximizer on $W-Z$. Subtracting the values for $W$ and $W-x$ gives \eqref{eq:marginal}. For $x$ packed, dropping its pack after deletion recovers at least three edges at cost seven.
\end{proof}

\subsection{Critical subgraphs and primary states}

A \emph{critical graph} will mean a 5-critical graph. It has no 4-coloring but every proper subgraph does. A critical subgraph need not be induced. Critical graphs have minimum degree at least four and are 2-connected, since colors can be permuted to agree at a cut vertex. They are 4-edge-connected too. For a cut of size at most three, color the shores separately. Each cut edge forbids only a quarter of the permutations on one shore.

\begin{lemma}\label{lem:criticalpacking}
Every critical subgraph $J$ of $Y$ is contained in its ordinary graph $W$. If $J\ne K_5$ and $x\in V(J)$ has $d_W(x)\ge5$, then $m_Y(x)\ge5$.
\end{lemma}
\begin{proof}
If $k>0$ red packs meet $J$, the cuts in $J$ at their intersections have total size at least $4k$ since $|J|\ge5$, but feasibility bounds the sum by $2k$.

Now $2t(W-x)\le d_W(x)-4$ for $J\ne K_5$. Indeed each counted component needs two edges to $x$ by \eqref{eq:cut}. At least four additional edges from $x$ go to the component containing the connected $J-x$. If uncounted this follows from $d_J(x)\ge4$. If counted, $J-x$ meets $a\ge2$ blocks since $|J|>5$. Summing the cuts at these intersections in $J$ gives $4a\le2(a-1)+d_J(x)$, so $d_J(x)\ge6$. Thus $m_Y(x)\ge(d_W(x)+4)/2$ by \eqref{eq:marginal}, which suffices by integrality.
\end{proof}

In a critical graph of maximum degree at most five call the vertices of degrees five and four \emph{high} and \emph{low}, respectively, relative to this graph.

A \emph{state} is a partition $(A,B,U)$ of $V(G)$ with $G[A],G[B]$ five-clique-free and $U$ the vacancies. Denote the sides in either order by $X,Y$. A state is \emph{full} if $U=\varnothing$ and \emph{primary} if it minimizes
\begin{equation}\label{eq:primary}
 \alpha(A)+\alpha(B)+5|U|.
\end{equation}
A minimum exists since the all-vacant state is allowed. Unless specified otherwise all states from now on are primary. We may compare with \emph{any} state satisfying the five-clique exclusions, regardless of later restrictions. Call $x\in X$ \emph{releasable} if $m_X(x)=5$, so vacating it preserves the minimum. A vacancy $v$ is \emph{open} toward $X$ if $G[X+v]$ has no five-clique, and \emph{closed} if open toward neither side.

\begin{lemma}\label{lem:primary}
The following hold in every primary state.
\begin{enumerate}[itemsep=.7em,topsep=.65em]
\item Every vacancy has at least four neighbors on each side, forming a clique at equality. An open vacancy has five neighbors on its open side, four on the other, and can be filled on its open side without changing the minimum.
\item Each $x\in X$ has $m_X(x)\le5$. If releasable, it is ordinary with exactly five neighbors on $X$, all ordinary. Its entire remaining neighborhood is a four-clique on $Y$ called its \emph{support} $Q_x$.
\item Each member of a critical subgraph $J$ of $G[X]$ is ordinary with ordinary degree four or five, and is releasable at five. Thus $\Delta(J)\le5$, every high is releasable with all its neighbors on $X$ used in $J$, and every nonreleasable member uses all its ordinary neighbors in $J$.
\end{enumerate}
\end{lemma}
\begin{proof}
At most four contacts on an open side would let us insert the vacancy at cost at most four by Lemma~\ref{lem:pack}. This proves (1) since the host degree bound then forces exactly five contacts on any open side and insertion costs at most five.

Vacating $x$ gives $m_X(x)\le5$. Equality requires $x$ to be ordinary with at least five ordinary neighbors by Lemma~\ref{lem:pack}. Apply (1) on the other side and the degree bound to get (2). Now (3) follows by Lemma~\ref{lem:criticalpacking} since $J\ne K_5$.
\end{proof}

\subsection{Exchanges at a five-clique}

For a vacancy $v$ suppose the \emph{completion} $D=Y+v$ contains a five-clique $F$. Every such clique contains $v$. Call $w\in F$ \emph{movable} if $D-w$ is five-clique-free and $m_D(w)\ge m_D(v)$. By \eqref{eq:primary} equality holds. Replacing $Y$ by $D-w$ for an \emph{alternative}, a movable $w\ne v$, passes the vacancy to $w$. This \emph{exchange} is reversible since $D$ stays the same. Every movable member has degree at most five in $D$, needing four neighbors opposite at its vacancy.

\Needspace{10\baselineskip}
\begin{lemma}\label{lem:alternatives}
In such a completion the following hold.
\begin{enumerate}
\item If $d_Y(v)=4$, all four other members of $F$ are alternatives and $F-v$ is a red pack on $Y$ meeting no other four-clique there.
\item If $d_Y(v)=5$ and $F$ is unique, there is an alternative. If $m_D(v)<5$, all four other members are alternatives.
\item Otherwise $v$ and its five neighbors on $Y$ induce $K_6$ less an edge. Precisely its two five-cliques occur. All four universal members, including $v$, are movable of degree five in $D$.
\end{enumerate}
\end{lemma}
\begin{proof}
In any graph $D$ with a five-clique $F$, each member of $F$ belongs to several four-cliques, so $F$ is contained in the ordinary graph $W$. Let $U=W-F$, $k_w=d_U(w)$ for $w\in F$, $K=e(F,U)$ and $g=t(U)$. By \eqref{eq:cut}, $2g\le K$. For $H=\alpha(W)-7-\alpha(U)=3+K-g$ we have
\begin{equation}\label{eq:common}
            \min\{H,4+k_w/2\}\le m_D(w)=m_W(w)\le H
            \qquad(w\in F).
\end{equation}
Indeed packing $Q=F-w$ with a maximizing packing of $U$ gives the upper bound, with equality precisely when $Q$ is red in $W-w$, equivalently in $D-w$. Otherwise every tree component counted by $t(W-w)$ misses $Q$, since all its blocks are red. Each needs two edges to $w$ by \eqref{eq:cut}, so $2t(W-w)\le k_w$ and \eqref{eq:marginal} gives the lower bound.

By \eqref{eq:common}, if $H\le4$ all marginals equal $H$ and every $F-w$ is red after deletion. For $H>4$ each $w$ with $k_w>0$ has marginal at least five. This applies to any three members seen by a vertex of $D-F$, since it forms a four-clique with them and so is ordinary, with $H\ge3+K/2>4$.

In a completion with unique $F$ all five deletions are admissible, so $m_D(w)\le m_D(v)\le5$ by minimality of the potential and Lemma~\ref{lem:pack}. For $H\le4$ all four alternatives work. Otherwise $K\ge2$ and $k_v\le1$, so some $w\ne v$ has $k_w>0$. Thus $w$ is an alternative and $m_D(v)=5$, requiring five contacts.

Two distinct five-cliques use different four-subsets of the five neighbors of $v$ on $Y$. Only the edge between the omitted members can be missing, and it must be. The tip outside $F$ gives each universal member marginal at least five. Deleting any of them is admissible, so all are movable of degree five.
\end{proof}

\subsection{Labels and incidences}

A four-clique on $Y$ is \emph{extendible} if it extends to a five-clique in $G$. Its \emph{label} $(Y,C)$ records the side and the class of any extension. The side name stays fixed as its occupants change. Such a four-clique makes the label \emph{present}. A five-clique in $Y+v$ gives the vacancy $v$ an \emph{incidence} with that side and class. There is at most one incidence per side, since two such cliques share four members.

\begin{lemma}\label{lem:incidence}
If $(Y,C)$ is present and $v$ is a vacancy in $C$, then $v$ is complete to every extendible four-clique on $Y$ with that label and has that incidence.
\end{lemma}
\begin{proof}
If $v$ misses a member of such a clique $Q$, both are tips and $v$ sees the other three. Four contacts on $Y$ would form a red pack overlapping $Q$, contrary to Lemma~\ref{lem:alternatives}(1). At five contacts $v$ sees a four-clique opposite and no vacancy. A core member in $C-Q$ exists and cannot occupy $Y$, so it belongs to that opposite clique. With $v$ the latter belongs to $C$ by Lemma~\ref{lem:tipsexterior}, requiring nine vertices with $Q$.
\end{proof}

\begin{lemma}\label{lem:retention}
In a completion $D=Y+v$ with five-clique $F$, let $Q$ be a four-clique in $D$ containing a movable member of $F$. If $Q$ extends by a vertex outside $D$, then $Q\subset F$. Consequently, an exchange on $Y$ removing $w$ from an extendible four-clique $Q$ on $Y$ has entrant $v$ complete to $Q$. It uses the label of $Q$ and substitutes $Q-w+v$ under that label. Exchanges preserve all~present~labels.
\end{lemma}
\begin{proof}
If $Q\not\subset F$, then $Q=S+b$ with $S=Q\cap F$ of size three, since the movable member has degree at most five in $D$. As $b$ sees $S$, every $p\in S$ has marginal at least five by the proof of Lemma~\ref{lem:alternatives}. Each deletion is admissible. Indeed, if there are two five-cliques, the movable member of $S$ already has five neighbors in the six-set. Thus $b$ is the tip outside $F$, so all of $S$ are universal there. Hence each $p\in S$ is movable of degree five.

For each $p\in S$ consider its vacancy, reached by one exchange if $p\ne v$. Its four opposite neighbors include the given extension of $Q$, since $p$ has no vacant neighbor. These four-cliques are red on the same unchanged side, so coincide in a pack $R$. Now $R\cup S$ is a seven-clique, although $R+p$ and $F$ meet only at $p$, contrary to Corollary~\ref{cor:seven}.

For the consequence, an extension other than $v$ is outside $D$, so either way $v$ sees all of $Q$. The departing $w$ extends $Q-w+v$. Reversibility excludes new labels.
\end{proof}

\begin{corollary}\label{cor:fixedclass}
In any connected family under exchanges of one vacancy with all others fixed, each possible position of that vacancy has fixed incidences. For a present label $(Y,C)$ the number of occupants of $C$ on $Y$ is constant. Any exchange changing them uses that label.
\end{corollary}
\begin{proof}
Incidences are exactly the present labels whose classes contain the vacancy by Lemmas~\ref{lem:incidence} and \ref{lem:retention}. Apply this at the end where a changing occupant is vacant. Both exchanged vertices then belong to $C$.
\end{proof}

\subsection{Filling a vacancy}\label{subsec:return}

Freeze all other vacancies. In a connected component under exchanges of the designated vacancy, with any fixed reversible restrictions, let $M$ consist of the vertices at which it can occur. Call these vertices \emph{mobile}. For each incidence label $i=(Y,C)$ occurring there, write $n_i=|M\cap C|$ and $h_i=|M\cap C\cap Y|$. By Corollary~\ref{cor:fixedclass} these count the mobile vertices with incidence $i$ and those occupying $Y$, respectively. The latter count is constant since both ends of an exchange are mobile. Let $b_i$ count mobile vertices with sole incidence $i$.

\begin{lemma}\label{lem:countmobile}
In this component,
\begin{equation}\label{eq:two}
                   \sum_i(n_i+b_i-2h_i)=2.
\end{equation}
If $i$ admits an exchange and the vacancy is closed whenever it has incidence $i$, then the class at $i$ has order at most six, $h_i\ge1$ and $n_i\le h_i+2$. Moreover $n_i\le2h_i$ if at every incidence of $i$ with four contacts at least two alternatives are allowed.
\end{lemma}
\begin{proof}
Each mobile vertex has one or two incidences, so $\sum_i(n_i+b_i)=2|M|$. An occupied mobile vertex has an incidence on its current side, witnessed by the first exchange vacating it on a path to its vacancy. This contributes once to $\sum_i h_i=|M|-1$.

At a closed vacancy the two blocking five-cliques meet only in the vacancy. Thus neither meets a seven-clique by Corollary~\ref{cor:seven}. In any incidence class of order at least seven the vacancy must therefore be a tip, since a core member would put both cliques in one class by Lemma~\ref{lem:tipsexterior}. An exchange there vacates a universal member, which cannot be closed. This proves the order bound for $i$.

There are at least four occupants, including a mobile one at an exchange. Thus $h_i\ge1$, $n_i\le h_i+2$, and only $h_i=1,n_i=3$ could give $n_i>2h_i$. Take an exchange between $v,w$ at $i$. Both have degree five in the completion, since at four contacts two allowed alternatives would give two mobile occupants. The class consists of the blocking five-clique $F$ and the third mobile member $z$, necessarily opposite. At their respective vacancies $v,w$ see four-cliques $R_v,R_w$ on that unchanged side.

If the class is noncomplete, one of $v,w$, say $v$, is in the core. Then $R_v+v$ contains $v,z$, forcing nine vertices in this class with $F$ by Lemma~\ref{lem:tipsexterior}. Otherwise both red packs $R_v,R_w$ contain $z$ and coincide. Now $F$ extends by $z$ and $R_v+v$ by $w$, contrary to Corollary~\ref{cor:seven}.
\end{proof}

\begin{corollary}\label{cor:full}
Exchanges of any designated vacancy can bring it to an open position. In particular there is a full primary state.
\end{corollary}
\begin{proof}
If always closed in the unrestricted component, all $b_i$ vanish. Lemma~\ref{lem:alternatives} gives an exchange everywhere and four alternatives at four contacts. Thus every term in \eqref{eq:two} is nonpositive, a contradiction. Open and fill each vacancy in turn.
\end{proof}

\subsection{Separating pairs and shared supports}

\begin{lemma}\label{lem:separator}
In a critical graph $J$ of maximum degree at most five, each separating pair $u,v$ consists of nonadjacent highs. Deleting them leaves exactly two components $E,D$, named so that all 4-colorings on $E+u+v$ give $u,v$ equal colors and all on $D+u+v$ give them distinct colors. Adding $uv$ on the first side or identifying $u,v$ on the second gives critical graphs of maximum degree at most five. Each of $u,v$ has three neighbors in $E$ and two in $D$. Separating pairs are vertex-disjoint.
\end{lemma}
\begin{proof}
Each component with $u,v$ admits a 4-coloring. The sides cannot all allow the same relation at $u,v$, or permutations would give a coloring of $J$. Thus one side forces each relation, $uv$ is absent, and these sides exhaust $J$ by criticality. No vertex in $D$ sees both $u,v$, since deleting one such edge allows a coloring, necessarily with $u,v$ equal, that respects the deleted edge too.

Neither modified graph is 4-colorable. Deleting the added edge permits a coloring, and for any other edge delete its counterpart in $J$ and use the relation forced by the unchanged side. As neither graph has isolates, both are critical. Hence $u,v$ have at least three neighbors each in $E$ and at least four between them in $D$. The degree bound forces equality, making both ends of the added edge and the identified vertex low.

Another separating pair $u,w$ with $w\in E$ would separate the first modified graph since $D+v$ stays connected. For $w\in D$, deleting $w$ and the identified vertex separates the second graph, since a component cut off from $v$ stays separate from a surviving neighbor of $v$ in $D$. Both contradict the low degrees just proved.
\end{proof}

Supports of releasable vertices on the same side are equal or disjoint. Indeed, separate releases give red packs on the unchanged opposite side by Lemma~\ref{lem:alternatives}(1).

\begin{lemma}\label{lem:sharers}
Let $x$ be a releasable member of a critical subgraph $J$ on $X$. All releasable vertices on $X$ sharing $Q_x$ form a clique. At most one is outside $J$, and none is outside if the clique contains a high of $J$.
\end{lemma}
\begin{proof}
Suppose $x,y$ are nonadjacent releasable vertices on $X$ with common support $Q$ on $Y$. Neither belongs to a component counted by $t(X)$, and neither single deletion creates such a component, since both marginals and degrees on $X$ are five. Thus all $k=t(X-\{x,y\})-t(X)$ new components touch both.

Release $x$, exchange it for any $q\in Q$, then transfer $y$ to $Y'=Y-q+x$, where it sees just $Q-q$. This saves $5-k$ on the first side and costs at most three on the second, since two four-cliques sharing a triangle prevent the new component from counting toward $t$. Hence $5-k\le3$. Equality would give a primary state for every $q$, forcing each to miss $Y-Q$ since it already sees five on the new side. But then $Q-q+x$ is isolated in $Y'$ and adding $y$ destroys a counted component, costing only two. Thus $k\ge3$.

Now take $x\in J$. If $y\notin J$ or $J-\{x,y\}$ is connected, at least four of the five side neighbors of $x$ stay together, impossible. For a separating pair, Lemma~\ref{lem:separator} puts all five in just two components, again impossible. Hence each sharer in $J$ sees all others and has room for at most one outside $J$, none if high.
\end{proof}

\section{Direct replacements and fixed labels}

From now on allow at most one vacancy. Exchanges preserve all present labels, but a release can destroy a label on its side. We first show how to restore it immediately.

\subsection{Replacements and swaps}\label{subsec:direct}

At a full state release a releasable $x\in X$ and exchange it for $y$ in its support $Q=Q_x\subseteq Y$. If $y$ is open toward $X-x$, fill it there. Call this a \emph{direct replacement} $x\to y$. Undoing the filling shows that $y$ is now releasable with support $Q-y+x$. Since it sees five vertices in $X-x$, its old neighbors on $Y$ were just $Q-y$. Thus substituting $x$ for $y$ on $Y$ is an isomorphism fixing all other vertices. The releasable set there is unchanged since the exchanged vertices have degree three there.

Call $x\in X$ \emph{exposed} if it belongs to no extendible four-clique on $X$.

\begin{lemma}\label{lem:swap}
At a full state a releasable $x\in X$ that is not exposed belongs to a unique extendible four-clique $R$ on $X$. Every $y$ extending $R$ belongs to $Q=Q_x$ and gives a direct replacement $x\to y$. It preserves all present labels and is reversible by the same rule. Call it a \emph{swap}.
\end{lemma}
\begin{proof}
Let $y$ extend $R=S+x$. Then $y\in Q$ by five-clique exclusion. The class $C$ of $R+y$ meets $X$ in just $R$. Indeed this is immediate for $C$ complete. Otherwise the edge $xy$ meets the core, putting $Q+x$ in $C$ by Lemma~\ref{lem:tipsexterior}. Thus $C=R\cup Q$. Release $x$ and exchange it for $y$. Any five-clique in the completion $X-x+y$ must contain $S+y$ by Lemma~\ref{lem:retention}, since $y$ is movable and $x$ extends $S+y$ from outside. Such a clique would belong to $C$ and use another member of $X$, impossible. Hence we can fill $y$.

For uniqueness suppose distinct $S_i+x$ have extensions $y_i$, $i=1,2$. The triangles $S_i$ meet since $x$ has only five neighbors on $X$. If they share $s,t$, the five-cliques $F_i=S_i+\{x,y_i\}$ share four members when $y_1=y_2$, and otherwise are linked by the five-clique $\{x,s,t,y_1,y_2\}$. Both contradict the description of $C\cap X$ above.

Thus $S_i=u+P_i$ with disjoint pairs $P_i$. In the ordinary graph $W$ of $X$, the triangles $x+P_i$ are contained in one component of $W-u$ by Lemma~\ref{lem:primary}. This component cannot be a tree of four-cliques, as both triangles would have to fit in one block. It contains five neighbors of $u$, and each component counted by $t(W-u)$ needs another by \eqref{eq:cut}. Hence $m_X(u)\ge5$ by \eqref{eq:marginal}. So $u$ is releasable with support meeting $Q$ at $y_1$, hence equal to $Q$.

The six-clique $D=Q+\{x,u\}$ meets each $F_i$ in three vertices. Since $|D\cup F_1\cup F_2|=10$, some $F_i$ has a different class from $D$ by Lemma~\ref{lem:class}. Thus $D$ is itself a class by Lemma~\ref{lem:twins}, so both pairs are special. Now $x$ belongs to three distinct classes $D,F_1,F_2$, contrary to Lemma~\ref{lem:specialcontacts}.

Only $R$ through $x$ and the red pack $Q$ through $y$ can lose their labels. Both retain them by substitution. Since $y$ is now releasable and $x$ extends $S+y$, the same holds in reverse.
\end{proof}

\Needspace{6\baselineskip}
\begin{lemma}\label{lem:types}
In Lemma~\ref{lem:swap}, let $C,D$ be the classes of $R+y,Q+x$ respectively. If equal, they induce $K_8$ or $K_8$ less one edge. Otherwise they are two five-cliques or a five-clique and a six-clique.

If a five-clique and a six-clique meet in just two vertices here, these are true twins $x,y$, impossible when $x$ has a releasable neighbor on $X$ of different support. In all other cases $C\cup D=R\cup Q$ and $x$ can swap with any universal member of this eight-set on $Y$. When $C\ne D$ and $|C\cup D|=8$, the universal members are exactly $C\cap D$, with $|D|-4$ on $X$ and $|C|-4$ on $Y$.
\end{lemma}
\begin{proof}
If $C=D$, the two four-cliques exhaust the class and each contains at most one tip. Otherwise both classes are complete since $xy$ meets the core of any noncomplete one, forcing equality by Lemma~\ref{lem:tipsexterior}. Neither contains a seven-clique by Corollary~\ref{cor:seven}, and at most one has order six by Lemma~\ref{lem:class}. If one does, Lemma~\ref{lem:twins} gives intersection size three or the true twins. A releasable neighbor of $x$ with different support misses $y$, excluding twins.

In the remaining cases the union has order eight. A universal member belongs to or extends each of $R,Q$, so it belongs to both classes. Conversely each common member is universal when the classes are distinct. This gives the counts, and every universal member on $Y$ extends $R$.
\end{proof}

\subsection{Required labels and the first family}

The \emph{occupants} of a present label $(X,F)$ are the members of $F$ on $X$. Each belongs to a witnessing four-clique. Indeed any additional occupant must be a tip missing a tip of the clique, by five-clique exclusion. Substituting tips still allows extension by a core member.

Call $(X,F)$ \emph{optional}, present or absent, if $(D,F)$ is a special pair with $(Y,D)$ present. All other labels are \emph{required}. Four vertices of the eight-set $D\cup F$ already occupy $Y$, ruling out a vacancy incidence with $(X,F)$. If both labels are present, their four-sets exhaust the eight vertices. Thus $X$ contains $F-D$ and two members of $D\cap F$, and $Y$ contains $D-F$ and the third member.

A vertex on $X$ is \emph{free} if it occupies no present required label on $X$. In particular exposed vertices are free. Allow the following steps on either side.
\begin{enumerate}
\item At a full state release a free releasable vertex.
\item With one vacancy exchange it for an alternative or fill it on an open side.
\item At a full state perform a swap as a single step, omitting intermediate comparisons.
\end{enumerate}

\begin{lemma}\label{lem:family}
There is a connected family $\mathcal F_0$ of primary states, containing full states and closed under these steps, in which the optional labels and the present required labels are fixed. In this family every filling puts a free releasable vertex on its side and all steps are reversible.
\end{lemma}
\begin{proof}
Among primary states with at most one vacancy choose a minimal nonempty set $\mathcal F_0$ closed under the steps. Each state can reach every other, since the reachable set is closed. No step loses a present required label by freeness and Lemmas~\ref{lem:retention} and \ref{lem:swap}. Thus presence of the six-clique labels, always required, is fixed, so optionality is fixed and hence so is presence of every required label. An open filling inserts a releasable vertex. Its side had no present required label containing it by Lemma~\ref{lem:incidence}, so it is free and the filling reversible. Corollary~\ref{cor:full} gives a full state.
\end{proof}

In $\mathcal F_0$ we may hold vertices on specified sides. A \emph{family} is a connected component under the steps respecting these holds. Thus any swap with unheld endpoints is allowed.

\begin{lemma}\label{lem:occupants}
Each present required label $(Y,D)$ has a constant number of occupants in $\mathcal F_0$. Call it \emph{active} if it ever supplies the four contacts on $Y$ of a vacancy in $\mathcal F_0$. It then has exactly four occupants, forming a clique. Distinct active labels on the same side have disjoint occupant sets at every state.
\end{lemma}
\begin{proof}
Only exchanges and swaps can change occupants, by freeness. Both substitute within the label, by Corollary~\ref{cor:fixedclass} for exchanges and by uniqueness of the two extendible four-cliques at a swap, applied in both directions. At four contacts the red pack meets no other four-clique, so it exhausts its label and misses every other label's occupants on that side. The four occupants therefore always form a clique. Disjoint occupant sets stay disjoint, since a common entrant would require a common departure.
\end{proof}

Call $(D,F)$ \emph{realized} in the orientation $(Y,D),(X,F)$ if it is a special pair and both labels are present together somewhere in $\mathcal F_0$.

\begin{lemma}\label{lem:roles}
At a full state of $\mathcal F_0$ let $x$ be releasable on $X$ with support label $(Y,D)$.
\begin{enumerate}
\item If $x$ is free, $(Y,D)$ is active and is the only present required label containing $x$ on either side. If also unexposed, $D$ is a six-clique in a realized special pair with the class of the extendible four-clique through $x$ on $X$.
\item If the support label is optional, $x$ belongs to the common triple of a realized special pair. Its unique extendible four-clique on $X$ is the four-set of the partner six-clique there. It can swap with either other member of the triple.
\item If $x$ is nonfree and its support required, both labels at the swap are required. Outside the true-twin case the two classes are five-cliques or coincide at order eight.
\end{enumerate}
For each pair realized as $(Y,D),(X,F)$, every member of $D\cap F$ has $(Y,D)$ as its only present required label throughout $\mathcal F_0$.
\end{lemma}
\begin{proof}
The incidences of a vacancy are exactly the present required labels containing it, by Lemma~\ref{lem:incidence} and exclusion of optional incidences. A free release gives only $(Y,D)$, at four contacts. Any extendible four-clique through this $x$ on $X$ has optional label $(X,F)$. The fifth member of $F$ belongs to the partner four-set on $Y$ and to the red pack $Q_x$. Thus these four-sets coincide, proving (1).

An optional support puts $x$, the fifth member of its class, in the partner six-clique as the lone triple member on $X$. The other two extend its four-set, giving (2) by Lemma~\ref{lem:swap}. In (3) a special pair in Lemma~\ref{lem:types} would make one label optional.

At realization only two members of $D$ occupy $X$ and one of $F$ occupies $Y$. Thus $(X,D)$ and $(Y,F)$ are absent and required since $F$ has only one possible partner. They stay absent, $(X,F)$ stays optional, and no third class meets the triple by Lemma~\ref{lem:specialcontacts}.
\end{proof}

In a family call a vertex \emph{potential toward $X$} if free and releasable on $X$ at some full state there. Its unique present required label $(Y,D)$ determines the orientation.

\begin{corollary}\label{cor:potential}
Whenever a vertex with just one present required label $(Y,D)$ is vacant in $\mathcal F_0$, it has just that incidence, at four contacts, and is open toward $X$. At a free release from $X$ any support member with just this one present required label gives a direct replacement if both vertices are unheld.
\end{corollary}
\begin{proof}
Use Lemmas~\ref{lem:incidence} and \ref{lem:primary} at the vacancy, and Lemma~\ref{lem:alternatives}(1) for the exchange.
\end{proof}

Call two present required labels \emph{paired} if they occur at a swap in $\mathcal F_0$ as in Lemma~\ref{lem:roles}(3) outside the true-twin case. Index the pair by its classes in the order of sides $A,B$. Write $V$ for their eight-set and $L$ for its universal members.

\begin{lemma}\label{lem:paired}
The four-sets of a paired index exhaust $V$ throughout $\mathcal F_0$. Only swaps of opposite members of $L$ can change their sides, leaving equal numbers of members of $L$ on each side, one, three or four. Each member of $L$ has just these two present required labels. It belongs to no other paired index, is never potential and belongs to no realized triple.
\end{lemma}
\begin{proof}
Presence forces disjoint four-sets exhausting $V$, so only swaps within $V$ can change them. With distinct classes both exchanged vertices must be common. These are the only two universal members, one on each side. Before and after the witnessing swap each occupies just one label on its side by Lemma~\ref{lem:swap} and redness of the support.

In a single class of order eight every five-clique through a universal member belongs to that class by Corollary~\ref{cor:seven}. Any tips must stay opposite and cannot swap since they are nonadjacent. Thus each side has three or four universal members, equally many on both sides. In either case the two fixed labels determine the paired index, and Lemma~\ref{lem:roles} excludes potential vertices and realized triples among its universal members.
\end{proof}

\subsection{Anchoring tips}\label{subsec:anchors}

For each active label $(Y,D)$ with $D$ noncomplete, in either orientation, we may hold a tip occupying $Y$ as an \emph{anchor}. Even without this hold, only an exchange at this label can remove the tip. Indeed it occupies a required label, Lemma~\ref{lem:retention} applies to exchanges, and the only noncomplete case of a swap in Lemma~\ref{lem:types} moves universal vertices of that class.

\Needspace{5\baselineskip}
\begin{lemma}\label{lem:anchors}
With any such anchors every one-vacancy state can reach a full state by exchanges and filling respecting them. We can choose anchors giving a family $\mathcal F$ with full states and the following properties.
\begin{enumerate}
\item Both incidence classes of every closed vacancy in $\mathcal F$ have order at most six.
\item Every potential vertex in $\mathcal F$ is universal in its support class, as is every unanchored member of its support at a witnessing free release.
\item At a free release in $\mathcal F$ with support class of order at least seven, each unanchored support member gives a direct replacement in $\mathcal F$.
\end{enumerate}
\end{lemma}
\begin{proof}
At an anchored incidence $(Y,D)$ the vacancy sees the tip, hence is universal. Another tip is on $X$ since the four occupants form a clique. Five contacts on $Y$ would force four opposite contacts forming a clique containing this other tip. Together with the vacancy it belongs to $D$ by Lemma~\ref{lem:tipsexterior}, requiring nine vertices. Thus there are four contacts on $Y$. An anchor can block an exchange only at its own label, leaving at least three alternatives there by Lemma~\ref{lem:alternatives}(1) and all alternatives elsewhere. As in Corollary~\ref{cor:full}, Lemma~\ref{lem:countmobile} ensures return to a full state.

Choose a state of $\mathcal F_0$ with as many active labels occupied by tips as possible. Anchor all these tips and take its component $\mathcal F$. By maximality every unanchored occupant of an active label is universal.

A closed vacancy in an incidence class of order at least seven must be a tip by the proof of Lemma~\ref{lem:countmobile}. The label is unanchored. Exchanging for an alternative vacates a universal member, necessarily open toward the other side. Its four contacts make the label active, now with an unanchored tip, a contradiction.

Every free release is allowed since anchors occupy required labels. It makes the support label active. A releasing tip would miss any anchor of its class, so the label would be unanchored and an exchange could place the tip there, again impossible. This proves (2). At order at least seven exchange for any unanchored support member. By (1) the new vacancy is open toward the releasing side.
\end{proof}

\Needspace{10\baselineskip}
\section{Separating supports and choosing replacements}

An edge in no five-clique, held across the two sides, prevents either end from being releasable since its support would contain the other. We choose a matching of such edges in $\mathcal F$ of Lemma~\ref{lem:anchors}.

\Needspace{6\baselineskip}
\begin{lemma}\label{lem:nomember}
No five-clique contains an edge $gt$ in either of the following cases.
\begin{enumerate}
\item Both ends are potential toward $X$ in $\mathcal F$ with different labels, possibly witnessed at different full states.
\item Both are releasable on $X$ in one full state with different supports.
\end{enumerate}
\end{lemma}
\begin{proof}
In (2) such a clique would meet both disjoint supports in the same vertex. In (1) call the ends $x,z$ with labels $(Y,D_x),(Y,D_z)$ and suppose both belong to a five-clique $F$. Write $Y_x,Y_z$ for the sets occupying $Y$ at the respective witnesses. Then $F\cap Y_x$ is nonempty, is contained in the support of $x$, and misses $D_z$ by disjointness of active occupant sets in Lemma~\ref{lem:occupants}. Similarly $F\cap Y_z$ is contained in $D_z$ and misses $D_x$. These disjoint nonempty subsets of $F-\{x,z\}$ include a singleton, say $F\cap Y_x=\{b\}$. Now $F-b$ is an extendible four-clique through the free $x$ on its side. By Lemma~\ref{lem:roles}(1), $(D_x,F)$ is special. But $D_x-F$ then has only three members, whereas all four occupants of $D_x$ on $Y_z$ belong to $D_x-F$.
\end{proof}

\subsection{Indices and marks}\label{subsec:indices}

To keep exchanges available, we balance holds on the two sides at the following indices, fixed throughout $\mathcal F$.
\begin{enumerate}
\item A potential vertex toward $X$ in $\mathcal F$ or a member of a triple realized with $(Y,D)$ uses its unique present required label $(Y,D)$, with one refinement. If $D$ is the six-clique of any special pair, realized or not, partition it into two triples, including every special triple. This is possible by Lemma~\ref{lem:specialcontacts}. Call the label \emph{split} and use a separate index for each triple, retaining the side.
\item The universal members of a paired eight-set use its paired index in both orientations.
\end{enumerate}
Lemmas~\ref{lem:roles} and \ref{lem:paired} make the assignments unambiguous.

Take a matching of edges in no five-clique, with indexed, unanchored ends. Hold the ends of each edge on specified opposite sides and call them \emph{marks}. The matching with these holds is \emph{admissible} if some state of $\mathcal F$, possibly with a vacancy, respects them and the numbers $r_A(k),r_B(k)$ of marks of index $k$ on $A,B$ satisfy
\begin{equation}\label{eq:balance}
                  |r_A(k)-r_B(k)|\le1\qquad\text{for each index }k .
\end{equation}
Take a component at these holds. No mark is releasable at a full state there.

At a vacancy incidence $i=(Y,D)$ every marked alternative uses this label (with its own triple if split) and has degree four in the completion. Indeed, test the exchange in $\mathcal F_0$. Paired members can never be vacant and every other indexed vertex has just one present required label. Apply Corollary~\ref{cor:potential}.

For a present required label $i=(Y,D)$ write $s_i=|D|$ and let $u_i,v_i$ count only marks indexed by $i$ on $X,Y$ respectively, combining its two triple indices if split. Thus $v_i-u_i\le1$, or at most two if split. All vertices indexed by $i$ are universal in $D$, by Lemma~\ref{lem:anchors}(2) for potential vertices and by completeness for realized triples. Let $\epsilon_i$ indicate an anchor at $i$. If present, another tip stays on $X$ since it misses the anchor and cannot be vacant by Lemma~\ref{lem:incidence}. This fixed tip is not indexed by $i$. Only $v_i+\epsilon_i$ vertices can block alternatives at $i$, since anchors block only their own labels. At four contacts exactly this many of the four occupants are held, since all four are alternatives and the label is active.

\begin{lemma}\label{lem:markedreturn}
Under any admissible matching every one-vacancy state can reach a full state by exchanges and filling respecting the holds. In an exchange component, $n_i\le 2h_i$ at each incidence label $i$ with $b_i=0$, in the notation of Section~\ref{subsec:return}.
\end{lemma}
\begin{proof}
If $b_i=0$, every vacancy with incidence $i$ is closed, so $s_i\le6$ by Lemma~\ref{lem:anchors}(1). Four occupants and a vacancy leave $u_i+\epsilon_i\le1$, hence $v_i+\epsilon_i\le3$. If the completion contains two five-cliques, Lemma~\ref{lem:alternatives}(3) gives a degree-five alternative. At marginal five any alternative has degree five by Lemmas~\ref{lem:pack} and~\ref{lem:alternatives}. In either case it cannot be marked, and an anchored incidence has only four contacts by Section~\ref{subsec:anchors}. Otherwise there are four alternatives, at most three held.

If $v_i+\epsilon_i\le2$, Lemma~\ref{lem:countmobile} gives $n_i\le2h_i$. Otherwise $i$ is split, $u_i=1$ and $v_i=3$, leaving $n_i\le2\le2h_i$. Thus \eqref{eq:two} gives some $b_j>0$, allowing a filling.
\end{proof}

\begin{corollary}\label{cor:spares}
At a full state with these holds the following choices are available.
\begin{enumerate}
\item If $p\ge1$ free releasable vertices on $X$ share a support, at least $p$ members of the support are unheld. At class order at least seven each gives a direct replacement respecting the holds.
\item If $p\ge1$ universal members of a paired index are releasable on $X$, at least $p-1$ opposite universal members are unmarked and each admits a swap with any of the $p$.
\end{enumerate}
\end{corollary}
\begin{proof}
For (1) write $i=(Y,D)$ for the support label. The support consists of the four occupants of this active label. The $p$ vertices are universal in $D$ and unmarked. Thus $u_i+p+\epsilon_i\le s_i-4$, allowing for the tip opposite an anchor. At order eight at least two tips occupy $X$, or its four members of $D$ would form an extendible four-clique of a required label, contradicting freeness. Then $u_i+p\le2$. Hence $v_i+p+\epsilon_i\le4$ in all cases, since only a six-clique can be split. This leaves $4-v_i-\epsilon_i\ge p$ choices. Apply Lemma~\ref{lem:anchors}(3).

For (2) both sides have equally many universal members by Lemma~\ref{lem:paired}. None can be an anchor, and \eqref{eq:balance} allows at most one more mark on $Y$ than on $X$. Every opposite universal member extends the acting four-clique, so Lemma~\ref{lem:swap} applies.
\end{proof}

\subsection{Choosing the matching}

Consider an edge $gt$ as in Lemma~\ref{lem:nomember}, requiring the witnesses in the current family at fixed holds. Either end may move. Call the mover $t$ and take a full state witnessing its releasability, together with $g$ in (2). Then $g$ is on $X$ too since no five-clique contains $gt$. Neither end is marked since each is releasable somewhere in this family. An anchor cannot be releasable either, since it would admit a swap in $\mathcal F_0$ contrary to Section~\ref{subsec:anchors}.

The indices are distinct in (1). In (2) free ends use their support labels, and ends with optional supports use their realized triples. These two kinds of indices indicate opposite sides. Equal labels for two free ends would give equal supports, and just one member of a realized triple on the six-clique side can have the optional support by Lemma~\ref{lem:roles}(2). Every remaining end uses a paired index, since adjacency to a releasable of different support excludes the true-twin case of Lemma~\ref{lem:types}. Such an index determines a single opposite support.

\begin{lemma}\label{lem:room}
Discard any subset of matching edges and insert $gt$, holding $g$ on $X$ and $t$ on $Y$. If the new matching satisfies \eqref{eq:balance}, it is admissible.
\end{lemma}
\begin{proof}
We need only move $t$ to $Y$ with $g$ fixed, even if we leave a vacancy. For a free $t$ release it and exchange it for an unheld support member by Corollary~\ref{cor:spares}(1) with the old holds. With optional support, $t$ is alone on $X$ in its triple, so at most one of the other two members is marked. Swap with an unmarked one by Lemma~\ref{lem:roles}(2).

At a paired index the new edge adds just one mark there, on $Y$. By the new balance at most as many old marks of this index survive on $Y$ as on $X$. Since $t$ is unmarked, equal numbers of universal members give a swap partner on $Y$ by Lemma~\ref{lem:types}. In both swap cases the partners cannot be anchors.
\end{proof}

\Needspace{9\baselineskip}
\begin{theorem}\label{thm:separate}
There is a family $\mathcal F_*$ at fixed marks and anchors, containing full states, with the following properties in both orientations.
\begin{enumerate}
\item Vertices potential toward $X$ in this family form cliques by support label, with no edges between different labels.
\item At every full state, adjacent releasable vertices on $X$ have equal supports.
\end{enumerate}
In particular at each full state the highs of every critical subgraph on either side induce a disjoint union of cliques of orders at most four.
\end{theorem}

\begin{proof}
Draw each matching edge as an arc from the index of its end on $A$ to that of its end on $B$, retaining parallel arcs. Among admissible matchings with the arcs partitioned into nonempty directed trails, require each index to occur at most once among the endpoints of open trails. This implies \eqref{eq:balance} since each trail contributes equally on both sides except at its open ends. Allowing the empty matching, maximize $\sum_P 3^{|P|}$ over such partitions, where $|P|$ counts arcs. Take any component at these holds as $\mathcal F_*$. It contains full states by Lemma~\ref{lem:markedreturn}.

Suppose an edge $gt$ of either kind occurs here. We can orient the new arc either way by choosing the mover. If neither index is an endpoint of an open trail, add the arc as a new trail. Otherwise take a longest open trail $P$ with an endpoint at either index and extend it there, closing it if both endpoints are involved. Discard the other trail with such an endpoint, if any, with all its arcs. The open endpoints are again distinct, so Lemma~\ref{lem:room} gives admissibility. Adding a trail increases the sum, as does extending $P$ since the discarded trail has length at most $|P|$ and $3^{|P|+1}>2\cdot3^{|P|}$.

This contradiction excludes both kinds of edges. Potential vertices of the same label form a clique by Lemma~\ref{lem:anchors}(2). In a critical subgraph, highs are releasable and those sharing a support form a clique by Lemma~\ref{lem:sharers}. All its edges are used by Lemma~\ref{lem:primary}, and neither side contains a five-clique.
\end{proof}

\subsection{Balancing the choices}

We now work in $\mathcal F_*\subseteq\mathcal F\subseteq\mathcal F_0$. Activity is still tested in $\mathcal F_0$. For classes of order five or six we still need to fill the vacancy after just one exchange. For each active label $i=(Y,D)$ let $P_i$ consist of the unheld vertices indexed by $i$ in $\mathcal F$ as in Section~\ref{subsec:indices}, including both triple indices if split. These sets are fixed and pairwise disjoint. Each member is universal in $D$ with sole present required label $i$. Every vertex potential toward $X$ with label $i$ in $\mathcal F_*$ belongs to $P_i$.

At a free release we want choices in $P_i\cap Y$. Omit $P_i$ and the marks indexed by $i$ from $D$, retaining any marks of other indices. At full states the remaining counts on $Y,X$ are respectively
\[
 R_i=4-v_i-|P_i\cap Y|,\qquad S_i=s_i-4-u_i-|P_i\cap X|.
\]
Call a full state \emph{balanced} if it minimizes over full states of $\mathcal F_*$
\begin{equation}\label{eq:firstmin}
 \sum_{i\ \mathrm{active}} (R_i-S_i-1)_+,\qquad a_+=\max\{a,0\}.
\end{equation}
Only the distribution of $P_i$ can change the summand, since
\[
         R_i-S_i-1=7-s_i+u_i-v_i+2|P_i\cap X|-|P_i|.
\]

\Needspace{6\baselineskip}
\begin{lemma}\label{lem:occupancy}
Let $x$ be free and releasable on $X$ in a full state with support label $i=(Y,D)$. Every $y\in P_i\cap Y$ gives a direct replacement $x\to y$ in $\mathcal F_*$. Every direct replacement by free release, one exchange and filling in $\mathcal F_*$ preserves \eqref{eq:firstmin}, as does every swap there at a paired index. At a balanced state,
\begin{equation}\label{eq:occ}
          |P_i\cap Y|\ge |P_i\cap X|+7-s_i+u_i-v_i .
\end{equation}
\end{lemma}
\begin{proof}
The four occupants of $i$ form the support, so Corollary~\ref{cor:potential} gives the replacements. For each $j=(Y',D')$ track $|P_j\cap X'|$ on the opposite side $X'$. Releasing $x$ decreases this count just for $i$. Exchanges preserve all counts since members of $P_j$ exchange only on $Y'$. A filling increases the count just for the sole incidence of the vacancy, since the entrant becomes potential. After one exchange this incidence is $i$. Thus all counts return, determining $R_j,S_j$ at full states. Paired swaps miss every $P_j$.

Suppose \eqref{eq:occ} fails at a balanced state, so the term for $i$ is positive. Release $x$. In the resulting exchange component some $j=(Y',D')$ satisfies $n_j+b_j>2h_j$ by \eqref{eq:two}. Thus $b_j>0$ by Lemma~\ref{lem:markedreturn}. Reach a vacancy with sole incidence $j$. It has four contacts on $Y'$, making $j$ active. Every unheld occupant is an alternative, so $h_j=4-v_j-\epsilon_j$. Fill the vacancy on $X'$ and evaluate $R_j,S_j$ in this full state.

Each mobile member of $D'$ on $X'$ just before filling has an incidence on $X'$, witnessed by its first departure on a path of exchanges to its vacancy. Thus it is outside $P_j$ and counts in $S_j$, which also counts an immobile tip if $j$ is anchored. Every mobile vertex with sole incidence $j$ belongs to $P_j$, since whenever vacant it can be filled on $X'$ respecting the holds and thus becomes potential. Apart from the vacancy, all such vertices are on $Y'$ by the first-departure argument. Counting the filled vertex once in each bound gives
\[
 n_j\le h_j+1+S_j-\epsilon_j,\qquad
 b_j\le 1+|P_j\cap Y'|=1+h_j+\epsilon_j-R_j .
\]
Thus $R_j<S_j+2$, so the term for $j$ is zero. This rules out $j=i$, which would restore the original counts. Thus $R_i-S_i$ drops by two, decreasing the term for $i$ while no other term increases, contrary to minimality.
\end{proof}

\begin{lemma}\label{lem:available}
At a balanced state let $x$ be free and releasable on $X$ with support label $i=(Y,D)$ and $s=|D|$. The following choices give direct replacements preserving balance. Each chosen vertex is universal in $D$.
\begin{enumerate}
\item For $s\le6$ take any member of $P_i\cap Y$. There are at least two at $s=5$. At $s=6$ there is at least one unless $D$ is a six-clique and the other member of $D$ on $X$ is marked and has no common neighbor with $x$ on $X$.
\item For $s\ge7$ take any unmarked nonanchor in the support. There are at least as many as the free releasables with that support.
\end{enumerate}
At any balanced state, a swap at a paired index between an unmarked releasable member and an unmarked opposite universal member preserves balance.
\end{lemma}
\begin{proof}
Part (2) follows from Corollary~\ref{cor:spares}. In (1) and (2) filling makes the entrant potential, hence universal by Lemma~\ref{lem:anchors}. Lemma~\ref{lem:occupancy} gives preservation of balance. For (1), $x\in P_i$ and $v_i-u_i\le1$ unless $i$ is split, so \eqref{eq:occ} gives the bounds except possibly at a split six-clique.

Suppose $P_i\cap Y=\varnothing$. By \eqref{eq:occ} we need $P_i\cap X=\{x\}$ and $v_i-u_i=2$, with one more mark on $Y$ in each triple. Take a special triple $L$ in $D$ with partner $F$. Every member of $L$ on $Y$ is marked. Indeed $D$ is complete and active occupant sets are disjoint by Lemma~\ref{lem:occupants}, so the support contains no anchor. After releasing $x$ we could exchange it for any unmarked member of $L\cap Y$. It would be open toward $X$ by Lemma~\ref{lem:specialcontacts}, since $X-x$ meets $D$ in just one vertex and $F$ in at most three. It would then be potential and in $P_i$.

Write $t=|L\cap X|\le2$. The triple index has $3-t$ marks on $Y$ and $2-t$ on $X$, so $t\ge1$. If $t=2$, then $x\in L$, forcing $F-D\subseteq X$ since $x$ sees only its support on $Y$. Thus $F\cap X$ realizes the pair. By Lemma~\ref{lem:roles}, both members of $L$ on $X$ have just the required label $i$. Neither can be an anchor and any mark would use this triple index, which has none on $X$. Thus both belong to $P_i$, impossible. Hence $t=1$ and the sole member of $L$ on $X$ is marked. It has no common neighbor on $X$ with $x\in D-L$ by Lemma~\ref{lem:specialcontacts} and anticompleteness of the wings.
\end{proof}

\section{Critical subgraphs and isolated copies of \texorpdfstring{$\Oh$}{O5}}\label{sec:critical}

For a critical graph $J$ with $\Delta(J)\le5$, let $\ell,h$ count its lows and highs. The highs induce the \emph{high graph}. For a critical subgraph on either side in Theorem~\ref{thm:separate} this graph is a disjoint union of cliques.

\subsection{Density and detachable four-cliques}\label{subsec:density}

An Ore composition deletes an edge $uv$ of $M$, splits a vertex $z$ of a disjoint graph $N$ into two nonadjacent vertices with its neighbors partitioned into two nonempty sets, and identifies the two vertices with $u,v$. The 5-Ore graphs are built from $K_5$ by Ore compositions. For $J$ as above, $2|E(J)|=4\ell+5h$, so $h$ is even. Every 5-Ore graph has $9|V|-4|E|=5$, since an Ore composition adds the two values and subtracts five. For a 5-critical graph $J$ that is not 5-Ore, Theorem~6 of Kostochka and Yancey~\cite{KY} gives $8|E(J)|\ge18|V(J)|-4$ on taking $k=5$ and $y_5=4$. Hence
\begin{equation}\label{eq:KY}
        |V(J)|-2h=\ell-h=9|V(J)|-4|E(J)|
        \begin{cases}
         =5 &\text{if $J$ is 5-Ore},\\
         \le 2 &\text{otherwise}.
        \end{cases}
\end{equation}
Thus $|V(J)|\le 2h+5$ in either case. Unless $J=K_5$, we have $|V(J)|\ge7$ and hence $h\ge2$. Indeed, at order six the missing edges form a matching, so two suffice for a 4-coloring and fewer leave a five-clique.

\begin{lemma}\label{lem:matching}
If the high graph has maximum degree at most one, $J$ is 5-Ore.
\end{lemma}
\begin{proof}
Suppose otherwise. Let $f,b$ count low--low and high--high edges. By \eqref{eq:KY}, $2f=4\ell-5h+2b\le8-h+2b\le8$. The highs are bipartite. Unless the lows contain a triangle they too are bipartite, giving a 4-coloring.

A low triangle leaves at most one other low edge. If some triangle vertex has no two adjacent high neighbors, two-color the highs so that its at most two high neighbors use at most one color. It retains at least three colors and every low retains at least two, so color the triangle and then the remaining lows.

Otherwise each triangle vertex sees both ends of a high edge. At least two such edges are distinct since $J$ excludes $K_5$. In a 2-coloring of the highs give one of their four ends a third color. If another low edge exists, avoid its ends' common neighbors when making this choice, possible since either end sees just three highs. Its lists then have sizes at least one and two. Isolated lows retain a color and the triangle has three two-element lists, not all equal. Hall's theorem finishes the coloring, a contradiction.
\end{proof}

For a separating pair $u,v$ of $J$, call $D$ of Lemma~\ref{lem:separator} a \emph{detachable four-clique} with \emph{endpoints} $u,v$ if it is a four-clique in $J$. Each member then has three neighbors in $D$ and one among $u,v$, by the degree and cut sizes.

\begin{lemma}\label{lem:suppress}
If the high graph is a disjoint union of cliques and $J$ is not 5-Ore, some high clique contains at least three highs that are not endpoints of any detachable four-clique.
\end{lemma}
\begin{proof}
Delete the original detachable four-cliques in any order, adding the edge $uv$ for each. The endpoint pairs are disjoint by Lemma~\ref{lem:separator}. The four-cliques consist of lows and are disjoint since each member has all its low neighbors there. Each deletion thus leaves the other pairs separating their cliques with both contacts at each endpoint intact. By Lemma~\ref{lem:separator} each step preserves criticality and demotes only the two endpoints among the surviving vertices. The final graph is not 5-Ore since each reverse step is an Ore composition with split factor $K_5$. Its high graph is induced on the original highs that were never endpoints. Apply Lemma~\ref{lem:matching}.
\end{proof}

\Needspace{12\baselineskip}
\subsection{The 5-Ore forms}

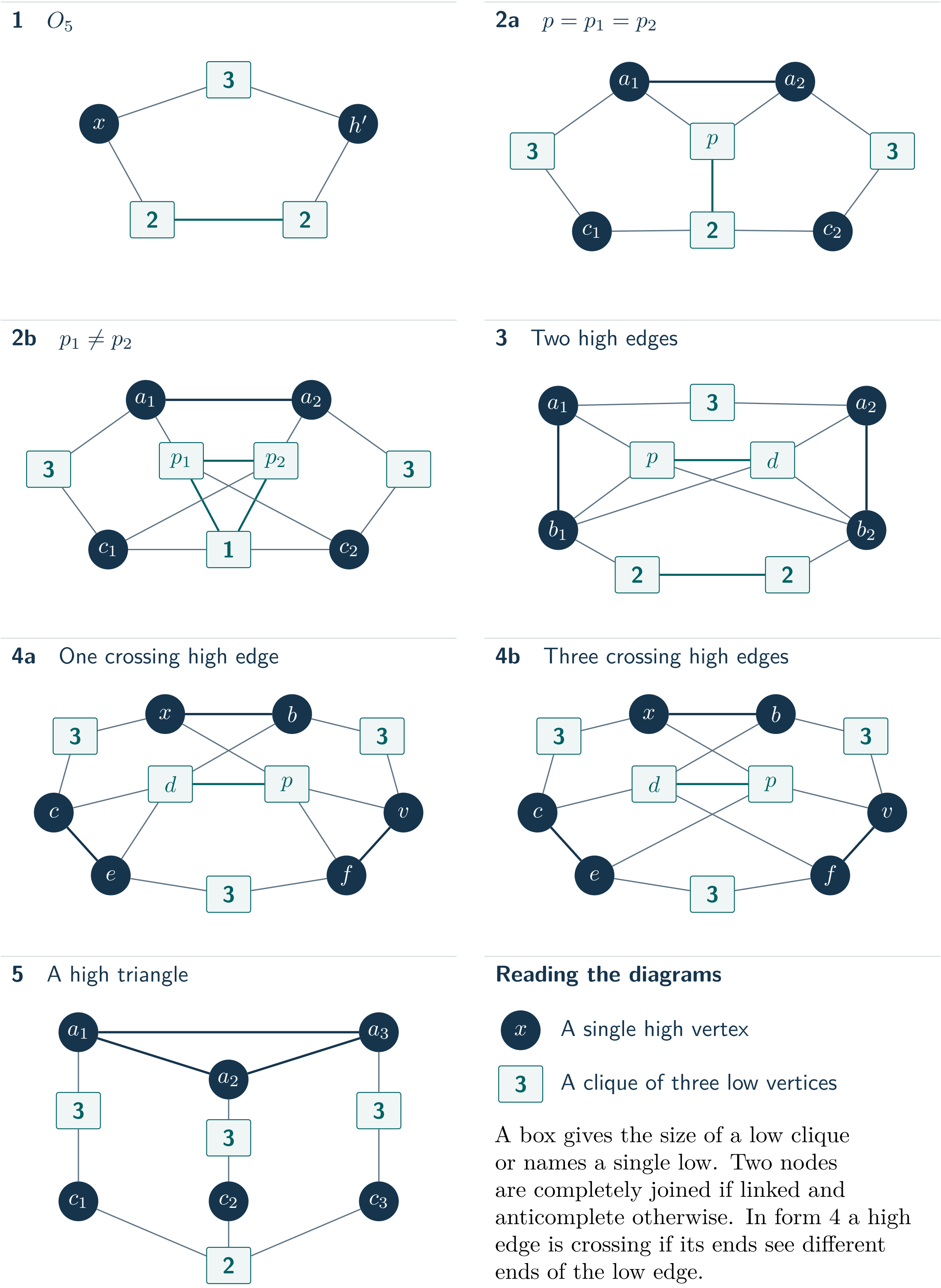
\begin{figure}[p]
\centering
\begin{tikzpicture}[
 high/.style={circle,draw=ink,fill=ink,inner sep=0pt,minimum size=6mm,
   text=white,font=\small},
 low/.style={rectangle,rounded corners=1pt,draw=teal,fill=teal!6,inner sep=0pt,
     minimum width=6.8mm,minimum height=5.6mm,text=teal,font=\sffamily\bfseries\small},
 bar/.style={draw=ink!70,line width=.55pt},
 hh/.style={draw=ink,line width=1pt},
 ll/.style={draw=teal,line width=.9pt},
 labelname/.style={text=ink,font=\sffamily\small,anchor=west}
]

\begin{scope}[shift={(3.68,-0.00)}]
\draw[ink!16,line width=.5pt] (-3.52,2.25) -- (3.52,2.25);
\node[labelname] at (-3.49,1.95) {\textbf{1}\quad \(O_5\)};
\node[high] (x) at (-2,0.37) {\(x\)};
\node[high] (h) at (2,0.37) {\(h'\)};
\node[low] (T) at (0,1.05) {3};
\node[low] (I) at (-1.18,-1.11) {2};
\node[low] (K) at (1.18,-1.11) {2};
\draw[bar] (x) -- (T);
\draw[bar] (h) -- (T);
\draw[bar] (x) -- (I);
\draw[bar] (h) -- (K);
\draw[ll] (I) -- (K);
\end{scope}
\begin{scope}[shift={(11.15,-0.00)}]
\draw[ink!16,line width=.5pt] (-3.52,2.25) -- (3.52,2.25);
\node[labelname] at (-3.49,1.95) {\textbf{2a}\quad \(p=p_1=p_2\)};
\node[high] (a1) at (-1.28,1.02) {\(a_1\)};
\node[high] (a2) at (1.28,1.02) {\(a_2\)};
\node[high] (c1) at (-1.86,-1.29) {\(c_1\)};
\node[high] (c2) at (1.86,-1.29) {\(c_2\)};
\node[low] (T1) at (-2.78,-0.05) {3};
\node[low] (T2) at (2.78,-0.05) {3};
\node[low] (p) at (0,0.1) {\(p\)};
\node[low] (D) at (0,-1.27) {2};
\draw[hh] (a1) -- (a2);
\draw[bar] (a1) -- (T1);
\draw[bar] (T1) -- (c1);
\draw[bar] (a2) -- (T2);
\draw[bar] (T2) -- (c2);
\draw[bar] (a1) -- (p);
\draw[bar] (a2) -- (p);
\draw[ll] (p) -- (D);
\draw[bar] (c1) -- (D);
\draw[bar] (c2) -- (D);
\end{scope}
\begin{scope}[shift={(3.68,-4.91)}]
\draw[ink!16,line width=.5pt] (-3.52,2.25) -- (3.52,2.25);
\node[labelname] at (-3.49,1.95) {\textbf{2b}\quad \(p_1\ne p_2\)};
\node[high] (a1) at (-1.28,1.02) {\(a_1\)};
\node[high] (a2) at (1.28,1.02) {\(a_2\)};
\node[high] (c1) at (-1.86,-1.29) {\(c_1\)};
\node[high] (c2) at (1.86,-1.29) {\(c_2\)};
\node[low] (T1) at (-2.78,-0.05) {3};
\node[low] (T2) at (2.78,-0.05) {3};
\node[low] (p1) at (-0.73,0.08) {\(p_1\)};
\node[low] (p2) at (0.73,0.08) {\(p_2\)};
\node[low] (D) at (0,-1.29) {1};
\draw[hh] (a1) -- (a2);
\draw[bar] (a1) -- (T1);
\draw[bar] (T1) -- (c1);
\draw[bar] (a2) -- (T2);
\draw[bar] (T2) -- (c2);
\draw[bar] (a1) -- (p1);
\draw[bar] (a2) -- (p2);
\draw[ll] (p1) -- (p2);
\draw[ll] (p1) -- (D);
\draw[ll] (p2) -- (D);
\draw[bar] (c1) -- (p2);
\draw[bar] (c2) -- (p1);
\draw[bar] (c1) -- (D);
\draw[bar] (c2) -- (D);
\end{scope}
\begin{scope}[shift={(11.15,-4.91)}]
\draw[ink!16,line width=.5pt] (-3.52,2.25) -- (3.52,2.25);
\node[labelname] at (-3.49,1.95) {\textbf{3}\quad Two high edges};
\node[high] (a1) at (-2.38,0.93) {\(a_1\)};
\node[high] (a2) at (2.38,0.93) {\(a_2\)};
\node[high] (b1) at (-2.38,-0.99) {\(b_1\)};
\node[high] (b2) at (2.38,-0.99) {\(b_2\)};
\node[low] (T) at (0,0.98) {3};
\node[low] (p) at (-0.93,0.09) {\(p\)};
\node[low] (d) at (0.93,0.09) {\(d\)};
\node[low] (I) at (-1.16,-1.68) {2};
\node[low] (K) at (1.16,-1.68) {2};
\draw[bar] (T) -- (a1);
\draw[bar] (T) -- (a2);
\draw[hh] (a1) -- (b1);
\draw[hh] (a2) -- (b2);
\draw[ll] (p) -- (d);
\draw[bar] (a1) -- (p);
\draw[bar] (a2) -- (d);
\draw[bar] (p) -- (b1);
\draw[bar] (p) -- (b2);
\draw[bar] (d) -- (b1);
\draw[bar] (d) -- (b2);
\draw[bar] (b1) -- (I);
\draw[bar] (b2) -- (K);
\draw[ll] (I) -- (K);
\end{scope}
\begin{scope}[shift={(3.68,-9.82)}]
\draw[ink!16,line width=.5pt] (-3.52,2.25) -- (3.52,2.25);
\node[labelname] at (-3.49,1.95) {\textbf{4a}\quad One crossing high edge};
\node[high] (x) at (-0.98,1.08) {\(x\)};
\node[high] (b) at (0.98,1.08) {\(b\)};
\node[high] (v) at (2.7,-0.44) {\(v\)};
\node[high] (f) at (1.82,-1.41) {\(f\)};
\node[high] (e) at (-1.82,-1.41) {\(e\)};
\node[high] (c) at (-2.7,-0.44) {\(c\)};
\node[low] (T) at (-2.37,0.74) {3};
\node[low] (U) at (2.37,0.74) {3};
\node[low] (W) at (0,-1.7) {3};
\node[low] (p) at (0.9,0) {\(p\)};
\node[low] (d) at (-0.9,0) {\(d\)};
\draw[hh] (x) -- (b);
\draw[bar] (b) -- (U);
\draw[bar] (U) -- (v);
\draw[hh] (v) -- (f);
\draw[bar] (f) -- (W);
\draw[bar] (W) -- (e);
\draw[hh] (e) -- (c);
\draw[bar] (c) -- (T);
\draw[bar] (T) -- (x);
\draw[ll] (p) -- (d);
\draw[bar] (x) -- (p);
\draw[bar] (b) -- (d);
\draw[bar] (c) -- (d);
\draw[bar] (v) -- (p);
\draw[bar] (e) -- (d);
\draw[bar] (f) -- (p);
\end{scope}
\begin{scope}[shift={(11.15,-9.82)}]
\draw[ink!16,line width=.5pt] (-3.52,2.25) -- (3.52,2.25);
\node[labelname] at (-3.49,1.95) {\textbf{4b}\quad Three crossing high edges};
\node[high] (x) at (-0.98,1.08) {\(x\)};
\node[high] (b) at (0.98,1.08) {\(b\)};
\node[high] (v) at (2.7,-0.44) {\(v\)};
\node[high] (f) at (1.82,-1.41) {\(f\)};
\node[high] (e) at (-1.82,-1.41) {\(e\)};
\node[high] (c) at (-2.7,-0.44) {\(c\)};
\node[low] (T) at (-2.37,0.74) {3};
\node[low] (U) at (2.37,0.74) {3};
\node[low] (W) at (0,-1.7) {3};
\node[low] (p) at (0.9,0) {\(p\)};
\node[low] (d) at (-0.9,0) {\(d\)};
\draw[hh] (x) -- (b);
\draw[bar] (b) -- (U);
\draw[bar] (U) -- (v);
\draw[hh] (v) -- (f);
\draw[bar] (f) -- (W);
\draw[bar] (W) -- (e);
\draw[hh] (e) -- (c);
\draw[bar] (c) -- (T);
\draw[bar] (T) -- (x);
\draw[ll] (p) -- (d);
\draw[bar] (x) -- (p);
\draw[bar] (b) -- (d);
\draw[bar] (c) -- (d);
\draw[bar] (v) -- (p);
\draw[bar] (e) -- (p);
\draw[bar] (f) -- (d);
\end{scope}
\begin{scope}[shift={(3.68,-14.73)}]
\draw[ink!16,line width=.5pt] (-3.52,2.25) -- (3.52,2.25);
\node[labelname] at (-3.49,1.95) {\textbf{5}\quad A high triangle};
\node[high] (a1) at (-2.32,1.08) {\(a_1\)};
\node[high] (a2) at (0,0.35) {\(a_2\)};
\node[high] (a3) at (2.32,1.08) {\(a_3\)};
\node[high] (c1) at (-2.32,-1.53) {\(c_1\)};
\node[high] (c2) at (0,-1.53) {\(c_2\)};
\node[high] (c3) at (2.32,-1.53) {\(c_3\)};
\node[low] (T1) at (-2.32,-0.13) {3};
\node[low] (T2) at (0,-0.55) {3};
\node[low] (T3) at (2.32,-0.13) {3};
\node[low] (P) at (0,-2.52) {2};
\draw[hh] (a1) -- (a2);
\draw[hh] (a2) -- (a3);
\draw[hh] (a1) -- (a3);
\draw[bar] (a1) -- (T1);
\draw[bar] (T1) -- (c1);
\draw[bar] (a2) -- (T2);
\draw[bar] (T2) -- (c2);
\draw[bar] (a3) -- (T3);
\draw[bar] (T3) -- (c3);
\draw[bar] (P) -- (c1);
\draw[bar] (P) -- (c2);
\draw[bar] (P) -- (c3);
\end{scope}
\begin{scope}[shift={(11.15,-14.73)}]
\draw[ink!16,line width=.5pt] (-3.52,2.25) -- (3.52,2.25);
\node[labelname] at (-3.49,1.95) {\textbf{Reading the diagrams}};
\node[high] at (-2.96,1.11) {\(x\)};
\node[labelname] at (-2.48,1.11) {A single high vertex};
\node[low] at (-2.96,.28) {3};
\node[labelname] at (-2.48,.28) {A clique of three low vertices};
\node[anchor=north west,text width=6.62cm,align=left,font={\small\hyphenpenalty=10000\relax}] at (-3.49,-.24)
  {A box gives the size of a low clique or names a single low. Two nodes are completely joined if linked and anticomplete otherwise. In form 4 a high edge is crossing if its ends see different ends of the~low~edge.};
\end{scope}
\end{tikzpicture}
\caption{The 5-Ore forms of Lemma~\ref{lem:forms}. In form 4, each pair of highs at a triangle meets both vertices of the low edge, one per high. One or three high edges are crossing, since each end of the low edge sees exactly three highs.}
\label{fig:ore}
\end{figure}

\begin{lemma}\label{lem:forms}
If $J\ne K_5$ is 5-Ore, $\Delta(J)\le5$ and its high graph is a disjoint union of cliques, then $J$ has one of the following forms (Figure~\ref{fig:ore}). The listed low cliques are disjoint and unspecified edges are absent.

All but form~\ref{form:three} come from one $K_5$. Split $k$ vertices into nonadjacent pairs, assigning the four incident edges at each split vertex two apiece. Join both members of pair $i$ to a new triangle $T_i$. These pairs are the highs. Each two pairs have one edge between them, and each vertex of the unsplit clique $R$ sees one member of each pair.
\begin{enumerate}
\item\label{form:one} For $k=1$ we get $\Oh$. The highs $x,h'$ share the triangle $T$ and see complementary pairs in the four-clique $P=R$.
\item\label{form:two} For $k=2$ name the pairs $a_i,c_i$ so that $a_1a_2$ is the high edge. In the triangle $D=R$ one vertex $p_i$ sees $a_i$ and the others see $c_i$. We allow $p_1=p_2$.
\item\label{form:three} In the exceptional form the high graph consists of the disjoint edges $a_1b_1,a_2b_2$. A low triangle is complete to $a_1,a_2$, and $b_1,b_2$ see complementary pairs in a low four-clique. Both ends of a low edge $R=pd$ see $b_1,b_2$, and $p,d$ see $a_1,a_2$, respectively.
\item\label{form:four} For $k=3$ the high edges may form a matching joining the three pairs cyclically. The highs of each pair see different ends of the edge $R$.
\item\label{form:five} Otherwise at $k=3$ the pairs are $a_i,c_i$ with high triangle $a_1a_2a_3$. Both ends of $R$ see the three isolated highs $c_i$.
\end{enumerate}
\end{lemma}

\begin{proof}
In the construction from one $K_5$, each high sees at most two highs. Any four pairs would induce six edges on eight vertices in disjoint cliques of order at most three. This requires two triangles. They would share at least two pair indices, giving two edges between those pairs. Thus $k\le3$. For $k=3$ the three high edges form a matching or a triangle.

Induct on the number of compositions without assuming criticality. Since every 5-Ore graph has minimum degree at least four, in the last composition $u,v$ receive exactly two neighbors each. Thus $u,v,z$ were low, $u,v$ become high and both factors inherit the degree and high graph conditions. Each of $u,v$ can see at most one old high component and must see it all. They cannot share one. Two copies of $K_5$ give $\Oh$. Every low in the list sees a high, so if $M\ne K_5$, both $u,v$ already see highs in $M$ and $N=K_5$. Neither factor can have form~\ref{form:three}, as each low there sees just one end of some high edge.

If $M\ne K_5$, neither end of $uv$ can belong to $T_i$, where it sees two nonadjacent highs. Both belong to $R$, so their high neighborhoods are disjoint cliques meeting each pair. For $k\ge2$ this gives two edges between pairs 1 and 2. Thus $k=1$, giving form~\ref{form:three} with the old highs as $a_1,a_2$.

If $N\ne K_5$, splitting in $R$ increases $k$ by one in the construction. Splitting in $T_i$ requires both highs of pair $i$ to be isolated in the high graph, so $k=1$. Each recipient takes one old high and one vertex of $T_i-z$, giving form~\ref{form:three} with the old highs as $b_1,b_2$.
\end{proof}

\Needspace{9\baselineskip}
\subsection{Exposed highs in \texorpdfstring{$\Oh$}{O5}}

\begingroup\setlength{\parskip}{.6\baselineskip}
For either side $X$ write $W_X$ for its ordinary graph. An \emph{isolated copy} of $\Oh$ is a component of $W_X$. It may have edges to red packs in $G[X]$.

Use $x,z$ for the two highs of $\Oh$, $T$ for the common triangle and $P=I\cup K$ for the four-clique with pairs seeing $x,z$ respectively. The graph $\Oh$ is critical. In a 4-coloring $T$ would force $x,z$ to share a color, leaving only three for $P$. A critical subgraph must contain a high and hence meet both $T$ and $P$ by minimum degree four. Each low it contains forces all its incident edges, so the subgraph is $\Oh$.

\begin{lemma}\label{lem:exposed}
At a full state in $\mathcal F_*$ every $\Oh$ on $X$ is induced and both highs are exposed.
\end{lemma}
\begin{proof}
By Lemmas~\ref{lem:primary} and~\ref{lem:sharers}, the nonadjacent highs are releasable with disjoint supports and use all their side contacts. No member of $T$ is releasable or it would share both supports by Theorem~\ref{thm:separate}. Thus $T$ uses all its ordinary contacts in the copy and is anticomplete to $P$, proving~inducedness.

Suppose $y$ extends $T+x$, the only four-clique through $x$ on $X$. Then $y\in Q_x$ misses $z$. Let $F=T+x+y$, $R=Q_x-y$ and $H=G-z-F$. Once $H$ is colored, Hall's condition on $F$ reduces to at least five colors in the union, since lists on $T$ have size at least four and those on $x,y$ at least three. In any 8-coloring of $G-z$, Lemma~\ref{lem:outside} at $z,F$ forces $N_H(x)=R\cup I$ and $N_H(y)$ to use the same five distinct colors. The two neighbors of $y$ in $H-R$ thus use the colors of $I$, so $y$ misses $K$.

When coloring $P$ last in $H$, each list has size at least three. If these lists admit a coloring of $P$, any color listed at either end of $I$ can be used on $I$. Indeed, if prescribing it there fails, Hall's theorem forces the other three lists to be the same triple containing it. Give the first end a color outside the triple, which exists by colorability, and use the prescribed color at the other end. Hence $y$ sees some member of $I$. Otherwise take an 8-coloring of $G-z$ and recolor $P$ in $H$ using on $I$ a color outside its old pair. The unchanged lists on $T,y$ cover the five old colors of $F$ since $x,y$ had identical lists. Thus $F$ can still be colored, although $N_H(y)$ has kept its colors,~a~contradiction.

Choose such an $a\in I$ missing some $s\in R$. Otherwise $Q_x+x+a$ is a six-clique meeting $F$ in just $x,y$, forcing true twins by Lemma~\ref{lem:twins}. Then both ends of $I$ see $y$ and hence all of $R$. The seven-clique $Q_x\cup I\cup\{x\}$ meets $F$ in two vertices, contrary to Lemma~\ref{lem:two}. Some $r\in R-s$ misses some $t\in T$, or the seven-clique $F\cup(R-s)$ links $F$ and $Q_x+x$ in a class of order eight. But then $a$ sees two universal vertices $x,y$ of this class, contrary to Lemmas~\ref{lem:eight} and~\ref{lem:tipsexterior}.

In $H-P-R$ put proxies on $(t,r)$ and $(a,s)$, joined precisely if $ts$ or $ar$ is present. Each pair sees at most $4+5$ surviving vertices, with either cross edge saving one at each pair. Color by the proxy observation of Section~\ref{subsec:proxy}. If the proxy colors differ, give them to $r,s$ respectively. If they agree, give the color only to $r$, which then misses both $t,a$. Finish $R$ greedily. An $R$-color is available at $a$ and one at $t$.

Since $a$ sees $x,y$, it has at least four choices. Thus the lists admit a coloring of $P$ and we may repeat an $R$-color on $I$. Now $x$ has at least four choices. The $R$-color available at $t$ survives since $T$ is anticomplete to $P$, and is outside the list at $x$. Thus $F$ can be colored, contradicting distinctness on $R\cup I$.
\end{proof}

\endgroup
\Needspace{7\baselineskip}
\begin{lemma}\label{lem:fourreps}
The host has no induced subgraph consisting of a triangle $T$, a four-clique $P=I\cup K$ anticomplete to it with two prescribed pairs, and four independent vertices each having neighborhood in this induced subgraph exactly $T\cup I$ or $T\cup K$, with both types present.
\end{lemma}
\begin{proof}
Color the exterior. The four independent vertices, called representatives, have lists of size at least four and $T$ has lists of size at least five. Choose two representatives seeing the same pair $I$. The list bounds on $I,K$ are $4,4,4,4$ or $5,5,3,3$. Thus any prescription at one member of $I$ extends over $P$ in increasing order of the remaining bounds. If the chosen representatives have distinct four-element lists, prescribe on $I$ a color outside their intersection. Otherwise color $P$ arbitrarily. Every representative retains at least two choices, and either one retains at least three or the chosen two have identical lists.

Select two choices per representative, taking three instead for one if possible. Forbid each selected set from occurring in full on $T$. There are at most three pairs and one triple. With at most nine incidences we can give the first vertex of $T$ a color in at most one forbidden set. If in a pair, exclude its partner too. The remaining two vertices then have at least $3\cdot2$ ordered choices of distinct colors, at most four forbidden by the two remaining pairs. Otherwise they have at least $4\cdot3$ choices, at most eight forbidden even counting the triple. Finish $T$ and then the representatives.
\end{proof}

\subsection{Eliminating isolated copies}

\begin{lemma}\label{lem:reddeletion}
At a balanced state let $x$ be high in a critical graph $J$ on $X$. Deleting $x$ preserves all old red packs. Additional red packs occur precisely when $J$ is an isolated copy of $\Oh$ in $W_X$, and are then exactly the two four-cliques of that copy left after deletion. Deletion creates no new isolated copy.
\end{lemma}
\begin{proof}
By Lemma~\ref{lem:pack} the new packs are those red in $W-x$, where $W=W_X$. If any appear, some meet $J-x$, or they remain feasible in $W$ since $N_W(x)\subseteq V(J)$. Partition $J-x$ into its $k\ge1$ nonempty intersections with these packs and the remainder, if any. At most $k$ edges join parts by feasibility, so their cuts in $J$ sum to at most $2k+5<4(k+1)$. Since $J$ is 4-edge-connected, there is no remainder and $4k\le2k+5$. Thus $k=2$, since $|V(J)|>5$. A part of size $s$ has cut size between $s(5-s)$ and $s+2$, forcing $s=4$. Now $|V(J)|=9$ and $|E(J)|\le12+2+5=19$, so $J$ is 5-Ore by \eqref{eq:KY}, hence $\Oh$ by Lemma~\ref{lem:forms}. It is induced by Lemma~\ref{lem:exposed}.

The two crossing edges exhaust the allowance of these two packs. Let $b$ count all other new packs. Testing all new packs together leaves at most $b$ edges between the other packs or from them to the rest of $W$, since none sees $x$. Thus $b=0$ by \eqref{eq:cut}, and the copy is isolated in $W$. Conversely an isolated copy leaves two feasible packs and only this component changes.

Without new packs, a newly isolated copy must have touched $x$, hence contains the connected $J-x$ and all five neighbors of $x$ in $W$. All five then had ordinary degree at least five before deletion. By Lemma~\ref{lem:primary} and Theorem~\ref{thm:separate} all shared the support of $x$, giving a five-clique by Lemma~\ref{lem:sharers}.
\end{proof}

Let $a_X$ count the isolated copies of $\Oh$ in $W_X$ and $r_X$ the red packs on $X$. Among balanced states minimize successively
\begin{equation}\label{eq:ra}
                a=a_A+a_B,\qquad r=r_A+r_B .
\end{equation}
Call states attaining both minima \emph{reduced}.

\begin{lemma}\label{lem:reduced}
At every reduced state $a=0$. If from such a state a direct replacement $x\to y$ of a high in a critical graph on $X$ leads to a balanced state, and $y$ sees some old ordinary vertex of $X-x$ (ordinary before deleting $x$), then this state is reduced and the red packs on $X$ are unchanged.
\end{lemma}
\begin{proof}
The opposite side changes by isomorphism. On $X$, inserting $y$ after deleting $x$ cannot create a red pack or isolated copy avoiding $y$. Indeed on deleting the ordinary entrant again all red packs persist by Lemma~\ref{lem:pack} and such a copy stays ordinary by Lemma~\ref{lem:criticalpacking}, hence isolated. If $y$ enters an isolated copy, its ordinary degree five makes it high there.

Suppose $a>0$. Fix a side $X$ with an isolated copy. Allow either high $x$ of any such copy on $X$ to make any direct replacement $x\to y$ of Lemma~\ref{lem:available}, without the contact condition. Such a choice exists. By Lemma~\ref{lem:exposed}, $x$ is free. The exception at order six is impossible since all five side contacts of $x$ belong to triangles in the copy. By Lemma~\ref{lem:reddeletion} and minimality of $a$, $y$ enters an isolated copy. Deleting either high from its respective side thus adds two red packs, so both minima in \eqref{eq:ra} persist.

In the common side $X-x$ the two copies leave disjoint pairs of red packs. Indeed overlap forces the same pair, since four edges on three packs violate feasibility. The common end of the two crossing edges then determines the same triangle $T$, so $y$ extends $T+x$, contrary to exposure. Hence $x,y$ have no common neighbor on $X-x$ since each uses all five side contacts in its copy. The active label has just the four occupants $Q_x$ on $Y$ by Lemma~\ref{lem:occupants}. Any further member of the support class $D$ besides $x$ and $Q_x$ would be a common neighbor on $X-x$ by universality of $x,y$ in Lemma~\ref{lem:anchors}. Hence $D=Q_x+x$.

Call any high $v$ of an isolated copy on $X$ in a reachable state a representative. Its sole present required label $(Y,D)$ is fixed by Lemma~\ref{lem:roles}. Its five neighbors outside $D$ induce a triangle $T$ and an edge $I$. None can move, since only representatives move and those of different labels are nonadjacent by Theorem~\ref{thm:separate}. The other high likewise fixes the complementary edge $K$ in $P$. This $P$ is the unique four-clique through $I$ staying on $X$, since at the witnessing copy any such clique is ordinary by Lemma~\ref{lem:pack} and is contained in the copy by isolation.

Thus each representative has a well-defined type $(T,\{I,K\})$. Two of one type cannot share a label, since when one is high the other would extend its four-clique with $T$. Hence each type is independent and has size at most three by Lemma~\ref{lem:fourreps}, since both pairs occur.

A type is present on $X$ if one of its representatives is on $X$, whether or not it is currently high in an isolated copy. Every type is present throughout. Indeed, both the departing and the entering representative have a partner of their own type in $X-x$, the other high of their respective copy. Thus no step loses or introduces a type on $X$. With $n$ types, the initial isolated copy gives at least $n+1$ representatives on $X$, all of distinct labels since each class has only one member there. Each such label supplies at least three representatives by trying two choices of Lemma~\ref{lem:available} at a witnessing copy. This gives $3(n+1)\le3n$.

Thus $a=0$. Deleting $x$ now creates no red pack or isolated copy. An entrant seeing a surviving old ordinary vertex cannot activate a copy, since that would put all five neighbors in old red packs. The second minimum preserves all red packs and the state is reduced.
\end{proof}

\section{Directed moves and 5-Ore witnesses}\label{sec:moves}

A \emph{trial} is any direct replacement $x\to y$ between full states in $\mathcal F_*$. Write $X'=X-x+y$, $Y'=Y-y+x$ and $Q=Q_x$. Thus $y$ is releasable on $X'$ with support $Q-y+x$. Fix a critical subgraph $J$ on $X$. The availability of the trial alone will imply $N_{X-x}(y)\cap V(J)\subseteq N_X(x)$, even if $x\notin V(J)$ (Lemma~\ref{lem:trial}). When $x$ is high in $J$, making the replacement can cost at most one other vertex its releasability (Lemmas~\ref{lem:separator} and~\ref{lem:persistence}).

\subsection{The tree test}

Call a component counted by $t$ a tree component. For a vertex $v$ of degree five on a side $S$, releasability is equivalent to no tree component of $G[S-v]$ touching $v$. Indeed, a releasable vertex is ordinary, so its original component does not count. Now use $m_S(v)=5+t(S)-t(S-v)\le5$ in both directions.

For $w\in X-x$, let $H=G[X-\{x,w\}]=G[X'-\{y,w\}]$. We test tree components in $H$ so that every block is an old four-clique on $X$. Consider a tree component $F'$ of $G[X'-w]$ touching $w$. If $y\notin F'$, then $F=F'$ is a tree component of $H$ missed by $y$. Otherwise $y$ has three neighbors in its block and one incident bridge if it sees $w$, two if it misses $w$. Each branch cut off from $y$ by such a bridge is a tree component $F$ of $H$ with $d_F(y)=1$. Each touches $w$, or it would be a tree component touching $y$ in $G[X'-y]$, contrary to releasability of $y$.

\begin{lemma}\label{lem:tree}
If a tree component $F$ of $H$ with $d_F(y)\le1$ meets $J$, then $x,w$ are the endpoints of a detachable four-clique of $J$ and $V(F)\cap V(J)$ is that four-clique.
\end{lemma}
\begin{proof}
\setlength{\parskip}{.30\baselineskip}
Let $T$ be any component of $J-\{x,w\}$ meeting $F$, hence contained in $F$. Write $c$ for its cut size in $J$ and $h_T$ for the number of highs of $J$ in $T$. The blocks of $F$ partition $T$ into $m$ parts. Since $T$ is connected and the blocks form a tree, exactly $m-1$ edges of $J$ join different parts. A part of size $s$ has cut size at least $s(5-s)$ plus its number of highs, even if it is not a clique in $J$. Summing gives
\begin{equation}\label{eq:treecut}
            4m+h_T\le c+2(m-1),\qquad 2m+2+h_T\le c,
\end{equation}
with equality only for parts of size one or four. If either $x$ or $w$ is outside $J$, then $T$ is $J$ or $J$ minus one vertex by 2-connectivity. Hence $c\le5$ and $m\ge2$ since $|V(J)|\ge7$, a contradiction.

At most one vertex of $T$ sees both $x,w$. Indeed, each block meeting $T$ is entirely ordinary on $X$ by Lemmas~\ref{lem:pack} and~\ref{lem:primary}. A common neighbor in $T$ has five ordinary neighbors counting its three block mates. Thus it is releasable, shares $Q$ with $x$ by Theorem~\ref{thm:separate} and sees $y$.

If $x,w$ separate $J$, then $c\le6$ by Lemma~\ref{lem:separator}. The modified critical graph on the $T$ side has exactly $h_T$ highs. The added edge has low ends or the identified vertex is low, and no vertex in $T$ loses a neighbor. Unless this graph is $K_5$, it has order at least seven and at least two highs by Section~\ref{subsec:density}. Then $m\ge2$ and $h_T\ge2$, violating \eqref{eq:treecut}. For $K_5$ the added edge would give three common neighbors of $x,w$. Thus only the detachable four-clique on the identification side can meet $F$.

Suppose now $T=J-\{x,w\}$ is connected. Then $m\ge2$. In $J$ each leaf part has just one edge to the other parts and at most two possible neighbors off $T$, so it has size at least three by minimum degree four. At size three the two vertices avoiding that edge would both see $x,w$. Thus each leaf part has size four. There are at least two, so $10\le|V(J)|\le 2h+5$ by \eqref{eq:KY}. Since $h$ is even, $h\ge4$.

Let $r$ count the highs among $x,w$ and $e$ indicate $xw\in E(J)$. Substituting $c=8+r-2e$ and $h_T=h-r$ in \eqref{eq:treecut} gives
\begin{equation}\label{eq:tree}
                      2m+h\le6+2r-2e .
\end{equation}
For $r=2,e=0$ the highs $x,w$ miss each other on $X$ since they use all their side contacts in $J$. Thus they have different supports by Lemma~\ref{lem:sharers}. A common neighbor in $T$ would be releasable and force equal supports. Thus $T$ contains ten distinct neighbors, giving $m\ge3$. By \eqref{eq:tree}, $m=3,h=4$ with equality in \eqref{eq:treecut}. Each part has size one or four. All three must have size four, giving $14=|V(J)|>2h+5$.

Otherwise $2m+h\le8$, so $m=2,h=4$. If $r=2$, the adjacent highs $x,w$ share $Q$. Both highs in $T$ see one of them, having at most four neighbors in $T$. If $r<2$, two highs in $T$ belong to the same block, hence are adjacent on $X$. One avoids the unique crossing edge and so sees $x$ and $w$. In either case two highs in $T$ share $Q$ by Theorem~\ref{thm:separate}, contradicting $d_F(y)\le1$.
\end{proof}

\subsection{Exclusion and persistence}

\begin{lemma}\label{lem:trial}
If $x\to y$ is a trial, no neighbor of $y$ in $X-x$ missed by $x$ belongs to a critical subgraph of $G[X]$.
\end{lemma}
\begin{proof}
Suppose $w$ is such a neighbor in $J$. If releasable, $w$ shares $Q$ since it sees $y$, giving $xw$ by Lemma~\ref{lem:sharers} even if $x\notin V(J)$. Thus $w$ is low. Each tree component $F'$ of $G[X'-w]$ touching $w$ contains a tree component $F$ of $H$ touching $w$ with $d_F(y)\le1$, as above. Since $w$ is low, Lemma~\ref{lem:tree} gives $V(F)\cap V(J)=\varnothing$. Thus each such $F'$ needs a separate neighbor of $w$ outside $V(J)\cup\{y\}$. All four neighbors of $w$ in $J$ and $y$ itself are in $X'$. Hence $t(X'-w)-t(X')\le d_{X'}(w)-5$, giving $m_{X'}(w)\ge5$. Now $w$ is releasable beside $y$, with support $Q-y+x$ by Theorem~\ref{thm:separate}, contrary to missing $x$.
\end{proof}

\Needspace{6\baselineskip}
\begin{lemma}\label{lem:persistence}
Suppose $x$ is high in $J$. Every other releasable $w$ on $X$ remains releasable on $X'$ except possibly when $x,w$ are the endpoints of a detachable four-clique of $J$ missed entirely by $y$. When preserved, its support changes by substituting $x$ for $y$ if it was $Q$, and is unchanged otherwise.
\end{lemma}
\begin{proof}
By Theorem~\ref{thm:separate}, Lemma~\ref{lem:sharers} and equality or disjointness of supports, $w$ sees $x$ if and only if it shares $Q$, equivalently if it sees $y$. Thus it retains side degree five, with the claimed support if releasable.

Otherwise a tree component $F'$ of $G[X'-w]$ touches $w$. Each tree component $F$ obtained from $F'$ in the tree test touches $w$ and must also touch $x$, or it would be a tree component touching $w$ in $G[X-w]$. Since $x$ is high, $F$ meets $J$. Lemma~\ref{lem:tree} puts the detachable four-clique with endpoints $x,w$ in each such $F$. These endpoints are nonadjacent highs, so $w$ misses $y$. If $y\in F'$, the two disjoint branches would both contain that four-clique. Thus $y\notin F'$ and misses the four-clique.
\end{proof}

\subsection{Optimal states and moves}\label{subsec:directed}

Among the reduced states of \eqref{eq:ra} maximize the number of releasable vertices on both sides combined. Call a state attaining all the extrema \emph{optimal}. Fix the acting side $X$. A \emph{move} is a trial $x\to y$ from an optimal to a balanced state satisfying both conditions.
\begin{enumerate}
\item There is a critical graph $J$ on $X$ in which $x$ is high and either $x$ is not an endpoint of a detachable four-clique of $J$ or $J=\Oh$.
\item At least one other releasable vertex of $X$ has the support $Q$ of $x$.
\end{enumerate}

\begin{lemma}\label{lem:move}
Every move leads to an optimal state. On $X$ the ordinary set and the releasable set both change just by replacing $x$ with $y$. On $Y$ the graph changes by isomorphism and its releasable set stays physically fixed.
\end{lemma}
\begin{proof}
The assertion on $Y$ follows from Section~\ref{subsec:direct}. Since $y$ sees the vertex in (2), Lemma~\ref{lem:reduced} gives a reduced state with the claimed ordinary set. By (1) the exception in Lemma~\ref{lem:persistence} need only be checked for $J=\Oh$. Here the vertex in (2) belongs to $J$ by Lemma~\ref{lem:sharers} and is in its detachable four-clique, since the common triangle has no releasables and the other high misses $x$. Thus $y$ has a neighbor on this clique, ruling out the exception. All other releasables persist and $y$ is releasable, so maximality gives the result.
\end{proof}

Call each ordinary nonreleasable vertex of $X$ \emph{fixed}. A \emph{packet} is a component of the graph induced by the fixed vertices. These vertices and hence the packets stay fixed under moves on $X$. By Lemma~\ref{lem:primary}, a critical subgraph meeting a packet contains it and uses every edge from it to ordinary vertices on the current side.

\subsection{Groups of releasable vertices}\label{sec:groups}

Call a critical subgraph of $G[X]$ a \emph{witness}. The releasables on $X$ with a given support $Q$ form a \emph{group} $P$. By Lemmas~\ref{lem:persistence} and~\ref{lem:move}, a move $x\to y$ interchanges $x\in P$ and $y\in Q$, leaving all other groups and supports fixed. The sets $P\cup Q$ are invariant under moves on $X$ and pairwise disjoint since distinct supports are disjoint. The label stays the same since both supports extend~into~$Q+x$.

\Needspace{9\baselineskip}
\begin{lemma}\label{lem:groups}
Suppose a group $P$ of size $p\ge2$ contains a high of a witness $J$. Write $D$ for the class of its support label $(Y,D)$ and $s=|D|$. Then $P$ is a clique in $G[X]$ contained in $V(J)$, $D\cap Y=Q$, and $2\le p\le s-4\le4$. The class contains a six-clique, with every member of $P$ universal in $D$. Distinct such groups have disjoint classes.

A nonfree member is possible only at $s=6$, with a true twin in $Q$ and a five-clique meeting $D$ in that pair, or at $s=8$ at a paired index for the two orientations of $D$. In the latter case every member of $P$ is nonfree.
\end{lemma}
\begin{proof}
Lemma~\ref{lem:sharers} gives $P\subseteq V(J)$ and the clique $Q\cup P$ of size at least six. Releasing a member in an unrestricted primary comparison shows by Lemma~\ref{lem:alternatives}(1) that $Q$ meets no other four-clique on $Y$. Any further member of $D$ there would see at least three of $Q$. Thus $D\cap Y=Q$, and the bounds and disjointness follow from Lemma~\ref{lem:class}.

Free members are universal by Lemma~\ref{lem:anchors}. For a nonfree member the support label is required since $D$ contains a six-clique. Lemmas~\ref{lem:roles} and \ref{lem:types} leave only a true twin at order six or a paired index at order eight. Both give universality. In the latter case the required four-set on $X$ covers $D\cap X$ by Lemma~\ref{lem:paired}.
\end{proof}

\subsection{A move at a terminal}

A high $x$ is a \emph{terminal} if it shares a low triangle $T$ with a nonadjacent high $c$, both complete to $T$ in the witness. By Theorem~\ref{thm:separate} and Lemma~\ref{lem:sharers}, the high neighbors of a releasable low, if any, form an entire component of the high graph.

\begin{lemma}\label{lem:terminal}
At an optimal state every 5-Ore witness $J$ has an exposed terminal $x$ with a second releasable $b$ in its group, and a move $x\to y$ using a potential $y$ toward $X$ in its support. In forms~\ref{form:two}--\ref{form:five} of Lemma~\ref{lem:forms} (Figure~\ref{fig:ore}) we may take $b$ high. In form~\ref{form:one} take $b$ on the low four-clique, adjacent to $x$.
\end{lemma}
\begin{proof}
In $\Oh$ both highs are exposed by Lemma~\ref{lem:exposed}. Since the copy is not isolated in $W_X$ by Lemma~\ref{lem:reduced} and the highs and $T$ use all their ordinary contacts, some member $b$ of the four-clique has an extra ordinary neighbor. Thus $b$ is releasable and shares the support of its adjacent~high~$x$.

In the larger forms every low except possibly $p_1=p_2$ in form~\ref{form:two} sees two nonadjacent highs or just one end of some high edge. Thus all but at most one low are fixed and $J$ is induced, as an extra edge would need two nonfixed lows.

Let $x$ be a terminal with an adjacent high $b$. They share a support $Q$. Since $b$ misses $T$, the highs have at most one common neighbor on $X$. Thus the support class has order six or seven by Lemma~\ref{lem:groups}. Since $T$ uses all its ordinary contacts in $J$, the only four-clique on $X$ through $x$ is $T+x$. If $x$ is free, it is exposed, since an extension would give a special pair with $Q+x+b$ by Lemma~\ref{lem:roles}(1), yet the intersection has size two.

In form~\ref{form:five} take any high edge $xb$. The high triangle with $Q$ gives order seven, so $x$ is free. In form~\ref{form:two} with $p=p_1=p_2$, orient $a_1a_2$ as $xb$ with $x$ free. Indeed, if both ends were nonfree, their true twins in $Q$ would be distinct by their different neighborhoods. Thus $p$ would see at least four of $Q+a_1+a_2$, hence at least five by Lemma~\ref{lem:outside}, enlarging the class beyond six.

In the remaining forms choose $xb$ so that distinct $p,d\in R$ see $x,b$ respectively and $d$ sees $c$. Take $a_1a_2$ with $p=p_1,d=p_2$ in form~\ref{form:two}, and $a_1b_1$ with $p,d$ as named in form~\ref{form:three}. In form~\ref{form:four} take a high edge crossing between the ends of $R$, possible since each end sees three highs. The mate $c$ of $x$ sees $d$.

If $x$ is nonfree, Lemma~\ref{lem:groups} gives a true twin $w\in Q$. By Lemma~\ref{lem:twins}, $Z=Q-w$ is anticomplete to $T$. Delete $x,w$, their eight common neighbors $T\cup Z\cup\{b,p\}$, and $c,d$. Put adjacent proxies on two disjoint pairs across $T,Z$. Each owner loses at least five neighbors, namely $x,w,c$ and its triangle mates on $T$, or its five neighbors in $Q+x+b$ on $Z$. Thus each proxy has degree at most nine. Color by the proxy observation of Section~\ref{subsec:proxy} and copy the proxy colors.

With $c,b,p$ uncolored, $d$ has at least two colors. Since only two members of $T$ are colored and $c$ has at most five neighbors outside $T+d$, color $c$ and then $d$. All remaining vertices besides $x,w$ see both and can be colored greedily. The eight common neighbors of $x,w$ use at most six colors, leaving two for $x,w$, a contradiction.

In every form choose $y$ by Lemma~\ref{lem:available}. At order six the other class member on $X$ is $b$, unmarked by releasability. Among the larger forms only form~\ref{form:three} has a low four-clique, with endpoints $b_1,b_2$, and we chose $a_1$. Hence the replacement preserves balance and gives a move. The filling makes $y$ free and releasable, hence potential.
\end{proof}

\subsection{Excluding a return}

\begin{theorem}\label{thm:noore}
At an optimal state, for each 5-Ore witness on $X$ there is a move after which no sequence of moves on $X$ can use the same group again.
\end{theorem}
\begin{proof}
For a 5-Ore witness $J$ take $x,b$ and the move $x\to y$ chosen in the proof of Lemma~\ref{lem:terminal}. Suppose a later move uses this group or departs from $J-x$. Stop just before the first such move. Then $y,b$ still share the support $Q'=Q-y+x$, where $Q$ was the support of $x$. By Lemma~\ref{lem:move}, $J-x$ remains ordinary on $X$ with unchanged releasability.

Both $x,y$ are potential toward $X$ with the same unique present required label $i$. Thus $y$ is free and $x\in P_i\cap Y$, so $y\to x$ remains a trial by Lemma~\ref{lem:occupancy}. We need only its availability. Since $x$ was exposed by Lemma~\ref{lem:terminal}, $y$ misses some $t\in T$. Thus Lemma~\ref{lem:trial} applied to $y\to x$ excludes $t$ from every current witness. One excluded ordinary neighbor excludes a fixed vertex, and two exclude a releasable one, by Lemma~\ref{lem:primary} and minimum degree four. Thus all of $T$ and then $c$ are excluded. Similarly exclusion passes between the highs at any remaining common low triangle.

Consider the clique $R$ of Lemma~\ref{lem:forms}. If $|R|=2$, both ends are fixed and $c$ sees at least one. Otherwise $c$ sees two fixed members of $R$. Indeed in $\Oh$ either of them, if releasable, would have shared the supports of both $c$ and $b$ before the move. In form~\ref{form:two} neither can be $p_1=p_2$. Hence all of $R$ is excluded.

In forms~\ref{form:two} and~\ref{form:five} each remaining isolated high loses two neighbors in $R$, so its common triangle and the high across it are excluded as well. In form~\ref{form:three}, $R$ excludes $b_1,b_2$ and hence their four-clique. In form~\ref{form:four} each high loses one neighbor in $R$, so exclusion passes along high edges as well as across triangles, reaching all remaining highs and triangles around the cycle from $c$.

Hence no vertex of $J-x$ can depart as a high of a witness. A move in the indicated group would require a witness containing $b$ by Lemma~\ref{lem:sharers}, also impossible.
\end{proof}

At an optimal state, count a group if a vertex of it can depart at some step of a finite sequence of moves on $X$ starting there. Identify groups by the invariant sets $P\cup Q$. The set of groups counted can only shrink, since we can prefix any continuation by the moves already made. Reach a state minimizing the count. A 5-Ore witness there or later would allow a further decrease by Theorem~\ref{thm:noore}.

\Needspace{10\baselineskip}
\section{Non-Ore witnesses and the proof of the theorem}

\Needspace{12\baselineskip}
\subsection{An obstruction to disjoint choices}

We adapt the independent set argument of Kierstead and Rabern~\cite{KR} using edge assignments to describe the kernel-perfect orientation in Lemma~10 of Kostochka and Yancey~\cite{KY14}.

\begin{lemma}\label{lem:edkernel}
Let $D$ be any 5-critical graph. If $I$ is independent and $\varnothing\ne B\subseteq V(D)$, then
\[
                  e_D(I\cap B,B-I)<\sum_{v\in B}(d_D(v)-3).
\]
\end{lemma}
\begin{proof}
Fix $I$, let $w(v)=d_D(v)-3$ and take a smallest nonempty violating $B$. For each nonempty $S\subseteq B$, subtract the bound for $B-S$, using zero for the empty set. At least $\sum_{v\in S}w(v)$ of the counted edges meet $S$. By Hall's theorem with $w(v)$ copies of each $v$, we can assign each counted edge to one end so that each $v\in B$ receives at least $w(v)$.

4-color $D-B$ and take the four colors in turn. Let $S$ be the uncolored vertices with no neighbor of the current color. While possible, choose $u\in S-I$ such that every edge from $u$ to $S\cap I$ is assigned to $u$, and remove $u$ and its neighbors from $S$. Give this color to the chosen vertices and the remaining members of $S\cap I$, which together form an independent set. Every vertex $v$ still uncolored sees this color along an edge not assigned to $v$. Edges to $D-B$ are unassigned. If choosing $u$ removed $v$, then $uv$ is assigned to $u$ for $v\in I$ and unassigned otherwise. For $v$ left in $S-I$ the stopping rule gives such an edge to $S\cap I$. No vertex can survive all four colors since $d_D(v)-w(v)=3$.
\end{proof}

\begin{lemma}\label{lem:count}
Let $J$ be a 5-critical graph of maximum degree at most five with $\ell-h\le2$. Suppose its high graph is a disjoint union of cliques of orders at most four, at least one of order three or four. The following choices cannot all be made.
\begin{enumerate}[itemsep=.65em,topsep=.6em]
\item Reserve any subset of the two-vertex high components. For each reserved pair designate one end and a triangle of lows complete to it.
\item For each high in a nonreserved high component of order at least two, choose two low neighbors. All chosen vertices are distinct. In the graph induced by the choices and the designated triangles, no component contains choices for two different highs.
\end{enumerate}
\end{lemma}
\begin{proof}
Suppose otherwise. Let $H$ count the highs in (2), $b$ the reserved pairs and $n$ the isolated highs. Then $H\ge3$ and $h=H+2b+n$ is even. Count each chosen low once and each vertex of each designated triangle once, with repetitions. Two designated triangles meeting at a low coincide, since it sees both designated ends and has only two low neighbors. A repeated triangle occurs twice and contains no choice. A single triangle contains at most two choices by (2). Thus no low is counted more than twice. If $d$ are counted twice and $q$ not at all, then
\[
             \ell=2H+3b-d+q,\qquad d\le2b .
\]

Start an independent set $I$ with the isolated highs and the nondesignated ends of reserved pairs. If possible add one high in a three-vertex high component with both choices off the designated triangles. Let $t\in\{0,1\}$ indicate this addition. The set is nonempty since otherwise $2H\le\ell\le H+2$. No doubly counted low sees $I$, since its two neighbors off its triangle are prescribed by designations or choices. For the lows $L$ seeing $I$, Lemma~\ref{lem:edkernel} with $B=I\cup L$ gives
\[
  5n+4b+3t=e_J(I,L)<2(n+b+t)+|L|\le2(n+b+t)+\ell-d .
\]
Thus $\ell\ge3n+2b+t+d+1$. Applying $\ell\le h+2$ to the count for $\ell$ and to its sum with this lower bound gives
\begin{equation}\label{eq:low3}
                  H+(2b-d)+q\le n+b+2\le5-q-t .
\end{equation}
If there is a three-vertex high component, then $H=3$ or $5$, so $n$ is odd and $b\le2$. Each designated triangle contains choices of at most one high, so $t=1$, forcing $H=3$. Otherwise~$H=4$.

Thus the $H$ highs form one clique $Y$, and in both cases \eqref{eq:low3} gives $q=0$, $2b-d\le1$, and $b\le H-1$. At $H=3$ we have $t=1$ and $n$ odd, so $n+b\le2$ gives $b\le1$. Each single triangle contains a choice, and any two single triangles contain at least three between them. They therefore have choices for different highs and are anticomplete by (2). Let $U$ be the lows off the triangles. All are choices, so each edge of $J[U]$ joins the two choices of one high.

Take $x\in Y$ with a choice on a designated triangle if possible, and any $x\in Y$ otherwise. Give $x$ and all designated ends color $1$, and the remaining highs outside $Y$ color $2$. Among edges of $J[U]$ chosen by highs other than $x$, at most one has both ends seeing $1$. Indeed, each designated end has at most one neighbor in $U$ and $x$ has only $4-H$ low neighbors besides its choices, giving at most $b+4-H\le3$ contacts to these edges. Give color $2$ to the high choosing this exceptional edge, or otherwise to a high in $Y-x$ with both choices off the triangles, which exists by $b\le H-1$ and the choice of $x$.

Complete $Y$ with $3$ or with $3,4$ according as $H=3$ or $4$. At $H=3$ the third low neighbor of a high in $Y$ may be another high's choice. Still, $4$ is available throughout $U$ and the high of color $3$ sees at most one low outside its choices. At $H=4$ both low neighbors of each high in $Y$ are its choices, so each vertex of $U$ sees only its choosing high in $Y$. Thus every vertex of $U$ retains a color in $\{3,4\}$, and the ends of any edge retain a common one. If the high choosing this edge has color $1$ or $2$, one end retains both $3,4$. Otherwise one end retains $1$ by construction. Hence we can color $U$.

Repeated triangles see only $1$ outside. On a single triangle let $y$ be the high choosing there. If $y=x$, a choice retains three colors. Otherwise $H=4$ since $b\le1$ at $H=3$. The color $3$ or $4$ of $y$ is forbidden at a choice but available at any unchosen member, whose neighbors off the triangle are highs outside $Y$ or other choices of $y$ by (2). Thus the three lists have size at least two and union at least three. Hall's theorem completes a 4-coloring, a contradiction.
\end{proof}

\subsection{Surviving highs and their groups}

Start at the minimum reached after Theorem~\ref{thm:noore}. Every witness on $X$ now or after further moves on $X$ is non-Ore. For a \emph{test}, take any such witness $J$ at the current state. Suppress just its original detachable four-cliques as in Lemma~\ref{lem:suppress}. The resulting graph $J_0$ is non-Ore and critical of maximum degree at most five, so $\ell-h\le2$ by \eqref{eq:KY}. Call the highs of $J_0$ the \emph{surviving highs}. They are the highs of $J$ other than the endpoints of the suppressed cliques. They retain all five side edges and induce a disjoint union of cliques of orders at most four, at least one of order three or four, by Theorem~\ref{thm:separate} and Lemma~\ref{lem:suppress}.

\medskip
Passing from $J$ to $J_0$ leaves the state unchanged. We apply Lemma~\ref{lem:count} to $J_0$ but count edges leaving $J$ and make all moves on $X$.

\medskip
For each high component of $J_0$ of order $g\ge2$ the test \emph{uses} the group $P$ with the common support $Q$ of these highs, given by Theorem~\ref{thm:separate} since their edges are old. Write $D$ for the support class, $s=|D|$ and $p=|P|$. By Lemma~\ref{lem:groups}, $P$ is a clique in $G[X]$ contained in $V(J)$. Its members are universal in $D$ and $D\cap Y=Q$. Since the surviving highs retain every side edge, $P$ remains in $J_0$ and its surviving highs form exactly this component. We have
\begin{equation}\label{eq:gps}
              2\le g\le p\le s-4\le4,\qquad e(P,X-V(J))\le p-g .
\end{equation}
In $J$ each member of $P$ uses at least four side edges and the $g$ surviving highs use all five. Each such high has $5-(s-5)=10-s$ neighbors in $X-D$. All are ordinary and nonreleasable, since a releasable neighbor would share $Q$ and belong to $D$. They are lows in both graphs and use all their ordinary contacts in $J$ by Lemma~\ref{lem:primary}.

At $s=6$ with a nonfree member $x$ of $P$, we have $g=p=2$. Reserve this pair and designate $x$. By Lemma~\ref{lem:groups} the five-clique extending its four-clique on $X$ meets $D$ in just $x$ and a true twin in $Q$. The other three vertices therefore form a triangle of lows in $J_0$ in one packet, as required by Lemma~\ref{lem:count}(1).

\subsection{Domains and qualified neighbors}

For each other group used, take $f(P)=p-1$ \emph{spares} in $Q$, more than the number of edges leaving $J$ at $P$. Together with the $p$ members of $P$, called \emph{selected}, they form the \emph{domain}. Choose it on first use as follows.
\begin{itemize}
\item If all selected members are free, take one member of $P_i\cap Q$ for the support label $i$ at $s=6$, and $p-1$ unmarked nonanchors in $Q$ at $s\ge7$. Lemma~\ref{lem:available} applies since at $s=6$ both selected members are unmarked by releasability. All domain members are potential toward $X$, the spares by filling.
\item Otherwise Lemma~\ref{lem:groups} gives a paired index at $s=8$. Take $p-1$ unmarked universal members of $Q$ by Corollary~\ref{cor:spares}.
\end{itemize}
All domain members are universal in $D$. Any selected member can be replaced by any spare in a trial preserving balance by Lemmas~\ref{lem:occupancy} and~\ref{lem:available}. Replacing a surviving high is a move of Section~\ref{subsec:directed}, since it has a group mate and is not an endpoint of a detachable four-clique.

Use only these moves, interchanging the selected member and the spare. The domains and all indicated trials remain available even between tests using the group. Indeed, the group and support change by this interchange alone and all others stay fixed by Section~\ref{sec:groups}. Even for groups first used at different times, the disjoint sets $P\cup Q$ each have at least six vertices and cannot fit in the same class. Their classes are disjoint by Lemma~\ref{lem:class}. In a free domain every member stays in $P_i$, with $i$ its only present required label. Thus selected members stay free and Lemma~\ref{lem:occupancy} still applies. Paired domains retain their swaps by Lemmas~\ref{lem:paired} and~\ref{lem:available}. A reserved group never moves, and the required label on $X$ witnessing nonfreeness stays present by Lemma~\ref{lem:family}.

For a surviving high $x$ in a nonreserved group used by the test, a neighbor $z$ in $X-D$ is \emph{qualified} if at most $p$ domain members see it. At least two qualify. Indeed, any four domain members form a four-clique extendible within $D$ by universality. Any further extension belongs to the same class. Thus for $p\ge3$ all $10-s$ neighbors qualify. For $p=2$ the domain triangle has $s-3$ common neighbors in $D$, leaving at most $8-s$ outside by Lemma~\ref{lem:trianglebound}.

\begin{lemma}\label{lem:qualified}
After $x$ moves to the spares, the packet of each of its qualified neighbors is absent from every witness on $X$ as long as $x$ remains a spare.
\end{lemma}
\begin{proof}
For each such neighbor $z$, at most $p-1$ selected members see $z$ since $x$ does. Pick a selected member $v$ missing $z$. The trial $v\to x$ is available whether or not $v$ belongs to a witness. Lemma~\ref{lem:trial} excludes $z$ and hence its entire packet.
\end{proof}

\Needspace{6\baselineskip}
\subsection{Separating the packets}

In a test, two distinct surviving highs $x,u$ in the nonreserved groups it uses are in \emph{conflict} if they have qualified neighbors in one packet $C$. A position records the state and the domains chosen so far. A test may add the domains it needs without making a move. From now on each move specifies a test and a conflict in it, and replaces either high by any spare of its group.

\Needspace{6\baselineskip}
\begingroup
\linespread{.95}\selectfont
\begin{lemma}\label{lem:noconflict}
We can reach a position where no test has a conflict.
\end{lemma}
\begin{proof}
Start with no domains. Among the reachable positions take one with as many domains as possible. No later test can add another. Let $\mathcal I$ consist of the groups from which a vertex can depart in some finite continuation under the conflict rule. As after Theorem~\ref{thm:noore}, reach a position minimizing $|\mathcal I|$. The set $\mathcal I$ stays fixed thereafter. Each group in a conflict belongs to $\mathcal I$, since either high may depart.

Suppose $\mathcal I\ne\varnothing$. We can bring in each of its current spares at least once in a finite sequence. For a spare still waiting, choose a continuation using its group. Just before the first such use, the spare is still available, so bring it in at that step. Since $\mathcal I$ is unchanged, repeat for the initial spares that have yet to enter.

Start the sequence with no charges. When $x$ departs in a conflict with $u$ over $C$, charge $x$ to $u$ until $x$ returns. Meanwhile $C$ misses every witness by Lemma~\ref{lem:qualified}. Thus $u$ stays selected, even in the same group, since to depart as a high it would need its edge into $C$. This holds even at the move returning $x$. Current charges have distinct packets, since a new packet meets the current witness.

Suppose the next move replaces $x$ in a conflict with $u$. Let $P$ be any group containing $x$ or $u$. The $c(P)$ current charges to members of $P$ use distinct edges to packets outside the current witness $J$. By \eqref{eq:gps},
\[
              c(P)\le e(P,X-V(J))\le p-g<p-1=f(P).
\]
Only the group containing $u$ can gain a charge, and it gains at most one. Thus $c(P)\le f(P)$ throughout.

Each final spare of $\mathcal I$ was selected initially or entered during the sequence. Its last departure therefore gives one live charge within $\mathcal I$. Hence $\sum_{P\in\mathcal I}c(P)=\sum_{P\in\mathcal I}f(P)$, so $c(P)=f(P)$ for every $P\in\mathcal I$. None of these groups satisfies the strict bound needed for the next move, contrary to $\mathcal I\ne\varnothing$.
\end{proof}

\begin{proof}[Proof of Theorem~\ref{thm:main}]
Reach a position as in Lemma~\ref{lem:noconflict}. If a witness $J$ remains on $X$, take its test. For $J_0$ we already have the reserved pairs and designated triangles. Choose two qualified neighbors per surviving high in each nonreserved high component of order at least two. Choices for different highs belong to distinct packets by the absence of conflicts. The choices and designated triangles consist of ordinary nonreleasable vertices. Every edge among them in $J_0$ is old, since suppression added edges only between original highs, which were releasable. Thus each component they induce is contained in one packet, contradicting Lemma~\ref{lem:count}.

Hence $G[X]$ is 4-colorable, since otherwise it contains a critical subgraph. Discard the domains and repeat the argument with $Y$ acting, starting from this optimal state with the minimization following Theorem~\ref{thm:noore}. All moves now preserve $G[X]$ up to isomorphism by Lemma~\ref{lem:move}. Using disjoint palettes gives an 8-coloring of the host, a contradiction. This proves \eqref{eq:uniform} of Section~\ref{subsec:reduction} and hence the theorem.
\end{proof}

\sln[\smallskip]{Formalization}%
After the first version of this paper appeared, Theorem~\ref{thm:main} and the $k=5$ case of the Kostochka--Yancey density bound~\cite{KY} were formalized in Lean~4~\cite{WangLean}.

\sln[\smallskip]{Acknowledgements}%
The research was partially supported by RGC Competitive Earmarked Research Grant 16308821.

\sln[\smallskip]{Declaration of generative AI use}%
During the preparation of the manuscript, the author used ChatGPT to assist with deriving the common upper bound on the five marginals in Lemma~\ref{lem:alternatives} and refining the charging argument in Lemma~\ref{lem:noconflict}. The author independently verified all proofs and takes full responsibility for the content of this work.

\endgroup
\clearpage
\pdfbookmark[1]{References}{references}

\end{document}